\documentclass[11pt]{article}
\usepackage[margin=1in]{geometry}
\usepackage{float}
\usepackage{amsmath,amssymb,amsthm,graphicx,booktabs,comment}
\usepackage{xcolor,ifpdf}
\usepackage[hidelinks]{hyperref}
\usepackage{cleveref}
\newtheorem{theorem}{Theorem}[section]
\newtheorem{lemma}[theorem]{Lemma}
\newtheorem{proposition}[theorem]{Proposition}

\theoremstyle{definition}

\newtheorem{assumption}[theorem]{Assumption}
\newtheorem{example}[theorem]{Example}
\theoremstyle{remark}
\newtheorem{remark}[theorem]{Remark}
\newenvironment{keywords}{\par\noindent\textbf{Keywords: }}{\par}

\newcommand{\email}[1]{\texttt{#1}}

\allowdisplaybreaks[4]
\date{}
\title{Two-stage least-squares identification of linear systems with multiplicative noise\thanks{Corresponding authors: Lu Wang.}}
\author{Zhaolei Liu\thanks{School of Mathematics and Statistics, Shandong Normal University, Jinan, China (\mbox{\email{719044@sdnu.edu.cn}}).}
\and Lu Wang\thanks{School of Mathematics, Statistics and Mechanics, Beijing University of Technology, Beijing, China (\mbox{\email{lucywang@bjut.edu.cn}}).}}

\ifpdf
\hypersetup{pdftitle={Two-stage least-squares identification of linear systems with multiplicative noise},pdfauthor={Zhaolei Liu and Lu Wang}}
\fi

\begin{document}
\maketitle

\begin{abstract}                          
Parameter identification for linear systems with stochastic disturbances is essential in diverse scientific and engineering domains. This paper proposes a two-stage least-squares (TS-LS) method for estimating the parameters of continuous-time linear systems with multiplicative noise from a single discretely observed trajectory. TS-LS first estimates the drift matrices from state increments and then estimates the diffusion matrices up to a common sign by matching empirical and theoretical covariance matrices within each segment of the trajectory. Under suitable excitation and sampling conditions, we establish the consistency and asymptotic normality of both estimators and derive their convergence rates and asymptotic covariance matrices. We further investigate how the sampling interval and segment length affect estimation accuracy. Numerical experiments illustrate the theoretical results and the application to stochastic optimal control.


\end{abstract}



\section{Introduction}
Consider the following continuous-time linear stochastic system with multiplicative noise:
\begin{equation}\label{eq:system0}
\left\{\begin{aligned}
dx(t) &= \big[A_0x(t)+B_0u(t)\big]dt
       + \big[C_0x(t)+D_0u(t)\big]dW(t), \\
x(0) &= \xi,
\end{aligned}\right.
\end{equation}
where $x(t)\in\mathbb{R}^p$ and $u(t)\in\mathbb{R}^q$ denote the state and control input, respectively, $\xi\in\mathbb{R}^p$ is the random initial state,  $W(t)$ is a one-dimensional standard Brownian motion, and $A_0,C_0\in\mathbb{R}^{p\times p}$ and $B_0,D_0\in\mathbb{R}^{p\times q}$ are constant matrices. Systems of the form \eqref{stoch_system} arise naturally in various fields, including mechanical engineering, electrical engineering, and mathematical finance. For example, random fluctuations in the stiffness of a mechanical oscillator induce a stochastic force proportional to its displacement \cite{ImkellerLederer1999}, whereas
in portfolio selection, the volatility of wealth depends on the amount invested in risky assets \cite{ZhouLi2000}. The diffusion coefficient may also depend on both the state and the control input, as in a motor drive where a common random disturbance affects both the damping coefficient and the actuator gain. The study of such systems has a long history in stochastic control theory, particularly in connection with stability
\cite{WillemsBlankenship1971}, stabilization
\cite{SunYong2018}, and optimal control
\cite{AitRami2000,SunLiYong2016}.

Despite the extensive study of these problems, the underlying system dynamics are rarely known precisely in practice. Instead, information about the system is typically available in the form of discrete observations of its state and control input. The problem of estimating unknown system parameters from input and output data has long been a central topic in system identification \cite{Ljung1999,Soderstrom1989,Chiuso2012}. For linear systems with additive noise, a variety of identification methods have been developed, including the least-squares method \cite{Ljung1999}, the instrumental variable method \cite{Young1970}, the prediction error method \cite{Ljung1978}, and subspace identification methods \cite{VanOverschee1994}.
More recently, Simchowitz et al.~\cite{Simchowitz2018} established finite-sample error bounds for least-squares estimation of linear dynamical systems from a single trajectory. When the noise is multiplicative, however, the conditional
covariance of the state increments depends on the state and control input, introducing additional challenges in the identification of the diffusion parameters. In what follows, we briefly review the relevant literature on the identification of systems with multiplicative noise in both discrete and continuous time.

\textbf{Discrete-time systems with multiplicative noise.} For multiple independent trajectories, Xing et al.~\cite{Xing2020,Xing2022} develop least-squares methods to jointly estimate the nominal system matrices and the covariance matrices of the multiplicative noise. Based on independent state and input samples, Coppens and Patrinos~\cite{Coppens2022} propose a least-squares approach to identify the second-moment dynamics of the
system. For a single trajectory, Di and Lamperski~\cite{Di2021} derive confidence bounds for least-squares estimates of the first and second moments of the random system matrices. However, the applicability of these methods to continuous-time systems warrants further investigation.

\textbf{Continuous-time systems with multiplicative noise.}
Nielsen et al.~\cite{Nielsen2000} and Kristensen et al. \cite{Kristensen2004} develop approximate maximum likelihood methods based on extended Kalman filtering to estimate unknown system parameters from discrete input and output observations. These methods require that the diffusion coefficient be independent of the state or that its dependence on the state can be removed by a change of variables. More recently, Brogat-Motte et al.~\cite{BrogatMotte2024} investigate the joint estimation of drift and diffusion coefficients of nonlinear controlled stochastic differential equations (SDEs) from multiple independent trajectories using the Fokker-Planck equation under a uniform ellipticity condition. For the scalar case of \eqref{stoch_system}, Huang et al.~\cite[Appendix A]{HuangJiaZhou2025} estimate all four parameters $A_0$, $B_0$, $C_0$, and $D_0$ from multiple trajectories by combining least-squares regression with quadratic variation matching. 

In this paper, we focus on identifying all four system
matrices in \eqref{stoch_system} from discrete observations of a single state and control trajectory.
Despite the aforementioned advances, several challenges remain to be addressed. The diffusion coefficient depends explicitly on the state
and control input, limiting the direct applicability of the methods in \cite{Nielsen2000,Kristensen2004}.
Furthermore, the diffusion covariance matrix
$(C_0x+D_0u)(C_0x+D_0u)^\top$ has rank at most one,
violating the uniform ellipticity condition in
\cite{BrogatMotte2024} whenever $p>1$.
While the drift is linear in the state and control input, the diffusion covariance is quadratic in these variables, giving rise to different excitation conditions for the estimation of the two sets of parameters. For uncontrolled diffusions, considerable progress has been made in parameter estimation
\cite{Kessler1999,Shoji1998,Singer2002} and the associated asymptotic theory \cite{Kessler1997,UchidaYoshida2012}.
The inclusion of control inputs, however, introduces
additional unknown parameters in both the drift and
diffusion coefficients. The consistency, convergence rates, and asymptotic distributions of estimators for all four matrices based on a single discretely observed trajectory remain to be fully characterized. These considerations lead to the following fundamental
question:
\par\medskip
\textit{How can we jointly estimate the drift and diffusion matrices of \eqref{eq:system0} from a single discretely observed trajectory with rigorous statistical guarantees?}
\par\medskip

To address this question, we propose a two-stage least-squares (TS-LS) estimation method that exploits the conditional first and second moments of the state increments. In the first stage, we estimate the drift matrices $A_0$ and $B_0$ by least squares based on the
Euler-Maruyama discretization of \eqref{eq:system0}. The resulting residuals provide information about the diffusion matrices $C_0$ and $D_0$ through their conditional second moments. However, matching these moments over the entire
observation horizon is generally insufficient to
identify both diffusion matrices. Thus, in the second stage, we partition the observed trajectory into a collection of non-overlapping segments and estimate
$C_0$ and $D_0$ by matching the empirical and theoretical covariance matrices within each segment. The main contributions of this work are summarized as follows:



\begin{itemize}
\item We propose a TS-LS method for jointly estimating
the drift and diffusion matrices from a single discretely observed trajectory. We establish that the drift matrices are uniquely identifiable and the diffusion matrices are identifiable up to a common sign. We further derive excitation conditions for the two stages and show that the condition for diffusion estimation implies that for drift estimation, whereas the converse does not hold.

\item We establish the consistency and asymptotic normality of both estimators and derive their asymptotic covariance matrices. For a fixed segment length $m$, the estimation errors for the drift and diffusion matrices are of orders $O_p(T_n^{-1/2}+h_n)$ and $O_p(L^{-1/2}+h_n)$, respectively, where $T_n$ denotes the observation horizon, $h_n$ the sampling interval, and $L$ the number of segments. Based on these results, we further investigate how the sampling interval and segment length affect estimation accuracy.
\item We conduct numerical experiments to illustrate the theoretical results and compare TS-LS with existing identification methods. We further apply TS-LS to stochastic linear quadratic optimal control of a motor drive system. In our simulations, the proposed method achieves higher accuracy in estimating the optimal feedback gain than direct policy iteration.
\end{itemize}

The remainder of this paper is organized as follows. Section 2 presents the formulation of the problem. Section 3 introduces the two-stage parameter estimation procedure. Section 4 establishes the theoretical properties of the proposed estimators. Section 5 presents numerical experiments and Section 6 concludes this work.

\textbf{Notation.}
Throughout this paper, $^\top$ denotes the transpose,
$\operatorname{tr}(\cdot)$ the trace, and $I_d$ the
$d\times d$ identity matrix. For vectors, $\|\cdot\|$ denotes the Euclidean norm, and for matrices, $\|\cdot\|_F$ denotes the Frobenius norm. The Frobenius inner product is defined by $\langle A,B\rangle_F=\operatorname{tr}(A^\top B)$.
For a sufficiently smooth function $f$, $\nabla^k f$
denotes its $k$th derivative, with $\nabla f=\nabla^1 f$, and $\|\nabla^k f\|$ denotes the induced operator norm. For scalar-valued functions, $\nabla f$ and $\nabla^2 f$ denote the gradient and Hessian, respectively. For a symmetric matrix $M$, $M\succ0$ (resp.\ $M\succeq0$) indicates that $M$ is positive definite (resp.\ positive semidefinite).
The operator $\mathrm{vec}(\cdot)$ denotes matrix
vectorization obtained by stacking columns, and
$\otimes$ denotes the Kronecker product.
Moreover, $\mathbb E[\cdot]$ denotes expectation and
$\mathbb E[\cdot\mid\mathcal F_t]$ denotes conditional
expectation with respect to $\mathcal F_t$.
The indicator of an event $E$ is denoted by $\mathbf 1_E$.
For a sequence $\{X_n\}$, $X_n\xrightarrow{p}X$,
$X_n\xrightarrow{\mathrm{a.s.}}X$, and
$X_n\xrightarrow{d}X$ denote convergence in probability,
almost surely, and in distribution, respectively.
The symbols $O_p(\cdot)$ and $o_p(\cdot)$ denote the
usual stochastic orders, and $a_n\asymp b_n$ means that
$a_n/b_n$ is bounded above and away from zero for
positive sequences $\{a_n\}$ and $\{b_n\}$.


\section{Problem Formulation}

Consider a complete filtered probability space $(\Omega,\mathcal F,\{\mathcal F_t\},\mathbb P)$ satisfying the usual conditions, where $\{W(t), 0 \le t < \infty\}$ is a standard {one-dimensional} Brownian motion with respect to $\{\mathcal F_t\}_{t\geq 0}$. Let $\mathcal U$ be the set of admissible controls, defined as the class of progressively measurable processes satisfying
$\mathbb E\int_0^t\|u(s)\|^2\,ds<\infty$ for $t\ge0$. Let us consider the following class of continuous-time linear time-invariant dynamical systems with multiplicative noise:
\begin{equation}
\label{stoch_system}
\left\{\begin{aligned}
&dx(t) = \big[ A_0 x(t) + B_0 u(t) \big] dt + \big[ C_0 x(t) + D_0 u(t) \big] dW(t), \\
&x(0) = \xi, \quad t \geq 0,  \quad  u\in \mathcal{U},
\end{aligned}\right.
\end{equation}
where $x(t)\in\mathbb R^p$ is the state and $u(t)\in\mathbb R^q$ is the control input. The initial state $\xi$ is an $\mathcal F_0$-measurable square-integrable $\mathbb R^p$-valued random vector. The matrices $A_0,C_0\in\mathbb R^{p\times p}$ and $B_0,D_0\in\mathbb R^{p\times q}$ are \textbf{unknown} constant matrices. By the definition of admissible controls and the linearity of the system coefficients, system \eqref{stoch_system} admits a unique strong solution with almost surely continuous sample paths \cite{LiSunYong2016}.


\begin{remark}
In system \eqref{stoch_system}, the diffusion
coefficient $C_0x(t)+D_0u(t)$ depends on the state
and control input. Such noise is referred to as
multiplicative noise. For additive noise, the
diffusion coefficient is independent of the state
and control input.
\end{remark}

Before formulating the identification problem, we first investigate whether the system parameters are uniquely determined by the transition probabilities of the state process. For any $x_0\in\mathbb R^p$, $v\in\mathbb R^q$ and $h>0$, consider system \eqref{stoch_system} with initial state $x(0)=x_0$ and constant control input $u(t)\equiv v$ on $[0,h)$. Let $P_h$ denote the corresponding transition kernel, defined by
\[
P_h(x_0,v;E):=\mathbb P\big(x(h)\in E\mid x(0)=x_0\big), \quad E\in\mathcal B(\mathbb R^p).
\]
The following proposition characterizes the
structural identifiability of the system parameters.

\begin{proposition}
\label{prop:structural_identifiability}
Consider two systems of the form \eqref{stoch_system} with parameter tuples $(A,B,C,D)$, $(\widetilde A,\widetilde B,\widetilde C,\widetilde D)$ and corresponding transition kernels $P_h$ and
$\widetilde P_h$, respectively. Then
\[
P_h(x_0,v;\cdot)=\widetilde P_h(x_0,v;\cdot),
\; \forall(x_0,v,h)\in
\mathbb R^p\times\mathbb R^q\times(0,\infty),
\]
if and only if
\begin{equation}
\label{eq:structural_identifiability}
A=\widetilde A,\; B=\widetilde B,\;
(C,D)=\pm(\widetilde C,\widetilde D).
\end{equation}
\end{proposition}
\begin{proof}
We first prove necessity. Fix $x_0\in\mathbb R^p$
and $v\in\mathbb R^q$, and define $Y(t):=x(t)-x_0$. Integrating the state equation over \([0,t]\) and using \(u(s)=v\), we have
\[
\begin{aligned}
Y(t)
&=\int_0^t(Ax(s)+Bv)\,ds
+\int_0^t(Cx(s)+Dv)\,dW(s)\\
&=t(Ax_0+Bv)+A\int_0^tY(s)\,ds+\int_0^t(Cx(s)+Dv)\,dW(s).
\end{aligned}
\]
Since the drift and diffusion coefficients satisfy
the global Lipschitz and linear growth conditions,
the standard moment estimate for SDEs gives
$\sup_{0\leq s\leq1}\mathbb E\|x(s)\|^4<\infty$.
Thus, for $0\leq t\leq1$,
\[
\begin{aligned}
\mathbb E\int_0^t\|Cx(s)+Dv\|^2\,ds
\leq 2\|C\|_F^2\int_0^t\mathbb E\|x(s)\|^2\,ds
+2t\|Dv\|^2<\infty.
\end{aligned}
\]
Thus, the stochastic integral is a square-integrable
martingale with zero expectation. Taking expectations,
we obtain
\[
\|\mathbb EY(t)\|
\leq t\|Ax_0+Bv\|
+\|A\|_F\int_0^t\|\mathbb EY(s)\|\,ds.
\]
By Gronwall's inequality,
\[
\|\mathbb EY(t)\|
\leq t\|Ax_0+Bv\|e^{\|A\|_Ft}
\leq Kt,\quad 0\leq t\leq1,
\]
where $K>0$ is independent of $t$. Consequently,
\[
\begin{aligned}
\|\mathbb EY(h)-h(Ax_0+Bv)\|
&\leq\|A\|_F\int_0^h\|\mathbb EY(s)\|\,ds\\
&\leq K\|A\|_F\int_0^h s\,ds
=\frac{K\|A\|_F}{2}h^2.
\end{aligned}
\]
By the definition of $P_h$, as $h\downarrow0$,
\begin{equation}
\label{eq:kernel_first}
\begin{aligned}
\int_{\mathbb R^p}(y-x_0)P_h(x_0,v;dy)&=\mathbb EY(h)=h(Ax_0+Bv)+O(h^2).
\end{aligned}
\end{equation}
Next, by the Cauchy--Schwarz inequality and
It\^o's isometry, we have
\[
\begin{aligned}
\mathbb E\|Y(t)\|^2
&\leq 2\mathbb E\left\|
\int_0^t(Ax(s)+Bv)\,ds\right\|^2+2\mathbb E\left\|
\int_0^t(Cx(s)+Dv)\,dW(s)\right\|^2\\
&\leq 2t\int_0^t\mathbb E\|Ax(s)+Bv\|^2\,ds+2\int_0^t\mathbb E\|Cx(s)+Dv\|^2\,ds\\
&\leq K(t^2+t)\leq 2Kt,
\end{aligned}
\]
where the last two inequalities follow from
$\sup_{0\leq s\leq1}\mathbb E\|x(s)\|^2<\infty$
and $0\leq t\leq1$, respectively.
Consequently,
\[
\|\mathbb E[Y(t)Y(t)^\top]\|_F
\leq\mathbb E\|Y(t)Y(t)^\top\|_F
=\mathbb E\|Y(t)\|^2
\leq 2Kt.
\]
Applying It\^o's formula to $Y(t)Y(t)^\top$ and
taking expectations, we obtain
\[
\begin{aligned}
\mathbb E[Y(h)Y(h)^\top]
&=\int_0^h\mathbb E\left[
(Ax(s)+Bv)Y(s)^\top\right]ds+\int_0^h\mathbb E\left[
Y(s)(Ax(s)+Bv)^\top\right]ds\\
&\quad+\int_0^h\mathbb E\left[
(Cx(s)+Dv)(Cx(s)+Dv)^\top\right]ds.
\end{aligned}
\]
The stochastic integral has zero expectation
since $\sup_{0\leq s\leq1}\mathbb E\|x(s)\|^4<\infty$.
Substituting $x(s)=x_0+Y(s)$ into the first
integrand, we have
\[
\begin{aligned}
&\left\|\mathbb E\left[
(Ax(s)+Bv)Y(s)^\top\right]\right\|_F\\
=&\left\|A\mathbb E[Y(s)Y(s)^\top]
+(Ax_0+Bv)\mathbb E[Y(s)]^\top\right\|_F\\
\leq &\|A\|_F\left\|\mathbb E[Y(s)Y(s)^\top]\right\|_F
+\|Ax_0+Bv\|\|\mathbb EY(s)\|
\leq Ks.
\end{aligned}
\]
The same bound holds for the second integrand.
For the third integrand, we have
\[
\begin{aligned}
&\mathbb E\left[(Cx(s)+Dv)(Cx(s)+Dv)^\top\right]\\
=& (Cx_0+Dv)(Cx_0+Dv)^\top+C\mathbb E[Y(s)Y(s)^\top]C^\top+C\mathbb E[Y(s)](Cx_0+Dv)^\top\\
&+(Cx_0+Dv)\mathbb E[Y(s)]^\top C^\top.
\end{aligned}
\]
It follows that
\[
\begin{aligned}
&\left\|\mathbb E\left[(Cx(s)+Dv)(Cx(s)+Dv)^\top\right]
-(Cx_0+Dv)(Cx_0+Dv)^\top\right\|_F\\
\leq &\|C\|_F^2
\left\|\mathbb E[Y(s)Y(s)^\top]\right\|_F+2\|C\|_F\|Cx_0+Dv\|\|\mathbb EY(s)\|\\
\leq & Ks.
\end{aligned}
\]
Combining the above estimates, we obtain
\[
\begin{aligned}
&\left\|\mathbb E[Y(h)Y(h)^\top]
-h(Cx_0+Dv)(Cx_0+Dv)^\top\right\|_F\\
\leq & 3K\int_0^h s\,ds
=\frac{3K}{2}h^2.
\end{aligned}
\]
By the definition of $P_h$,
\begin{equation}
\label{eq:kernel_second}
\begin{aligned}
&\int_{\mathbb R^p}(y-x_0)(y-x_0)^\top
P_h(x_0,v;dy)=\mathbb E[Y(h)Y(h)^\top]\\
=&h(Cx_0+Dv)(Cx_0+Dv)^\top+O(h^2).
\end{aligned}
\end{equation}
Since $P_h(x_0,v;\cdot)=\widetilde P_h(x_0,v;\cdot)$
for all $x_0\in\mathbb R^p$, $v\in\mathbb R^q$
and $h>0$, it follows from \eqref{eq:kernel_first}
that
\[
h(Ax_0+Bv)+O(h^2)
=h(\widetilde Ax_0+\widetilde Bv)+O(h^2).
\]
Dividing both sides by $h$ and letting $h\to0$,
we obtain $(A-\widetilde A)x_0+(B-\widetilde B)v=0.$ 
Taking $v=0$, we have
$(A-\widetilde A)x_0=0$ for all $x_0\in\mathbb R^p$,
which implies that $A=\widetilde A$.
Similarly, taking $x_0=0$ gives $B=\widetilde B$.

Applying the same argument to
\eqref{eq:kernel_second}, we obtain
\begin{equation}
\label{eq:diffusion_identification}
\begin{aligned}
(Cx_0+Dv)(Cx_0+Dv)^\top=(\widetilde Cx_0+\widetilde Dv)
(\widetilde Cx_0+\widetilde Dv)^\top,
\end{aligned}
\end{equation}
for all $x_0\in\mathbb R^p$ and $v\in\mathbb R^q$.
Taking the trace of both sides of
\eqref{eq:diffusion_identification}, we have
\[
\|Cx_0+Dv\|^2
=\|\widetilde Cx_0+\widetilde Dv\|^2.
\]
If $Cx_0+Dv=0$, then
$\widetilde Cx_0+\widetilde Dv=0$.
Otherwise, multiplying both sides of
\eqref{eq:diffusion_identification} on the right
by $Cx_0+Dv$, we obtain
\[
\begin{aligned}
\|Cx_0+Dv\|^2(Cx_0+Dv)=(\widetilde Cx_0+\widetilde Dv)
(\widetilde Cx_0+\widetilde Dv)^\top(Cx_0+Dv).
\end{aligned}
\]
Thus, $Cx_0+Dv$ and
$\widetilde Cx_0+\widetilde Dv$ are collinear.
Since they have the same norm, we conclude that $\widetilde Cx_0+\widetilde Dv
=\pm(Cx_0+Dv).$

It remains to show that the sign is independent
of the choice of $x_0$ and $v$.
Suppose, to the contrary, that there exist
$(x_1,v_1)$ and $(x_2,v_2)$ such that
$Cx_i+Dv_i\neq0$, $i=1,2$, and
\[
\begin{aligned}
\widetilde Cx_1+\widetilde Dv_1=Cx_1+Dv_1,\;
\widetilde Cx_2+\widetilde Dv_2=-(Cx_2+Dv_2).
\end{aligned}
\]
By linearity, $\widetilde C(x_1+x_2)+\widetilde D(v_1+v_2)=(Cx_1+Dv_1)-(Cx_2+Dv_2).$ On the other hand, taking $x_0=x_1+x_2$ and $v=v_1+v_2$, we have
\[
\begin{aligned}
\widetilde C(x_1+x_2)+\widetilde D(v_1+v_2)=\pm\big[(Cx_1+Dv_1)+(Cx_2+Dv_2)\big].
\end{aligned}
\]
Comparing the above two equalities gives either
$Cx_1+Dv_1=0$ or $Cx_2+Dv_2=0$, a contradiction.
Therefore, there exists a common sign
$\delta\in\{-1,1\}$ such that
\[
\widetilde Cx_0+\widetilde Dv
=\delta(Cx_0+Dv)
\]
for all $x_0\in\mathbb R^p$ and $v\in\mathbb R^q$.
Taking $v=0$ and $x_0=0$, respectively, we obtain
\[
\widetilde C=\delta C,\;
\widetilde D=\delta D.
\]
This proves the necessity.

Conversely, suppose that $A=\widetilde A$,
$B=\widetilde B$, and
$(\widetilde C,\widetilde D)=\delta(C,D)$
for some $\delta\in\{-1,1\}$.
Let $\widetilde W(t)=\delta W(t)$.
Since $\widetilde W$ is also a standard Brownian
motion and $\delta^2=1$, we have
\[
\begin{aligned}
dx(t)
&=(Ax(t)+Bv)\,dt+(Cx(t)+Dv)\,dW(t)\\
&=(\widetilde Ax(t)+\widetilde Bv)\,dt
+(\widetilde Cx(t)+\widetilde Dv)\,d\widetilde W(t).
\end{aligned}
\]
By uniqueness in law, the two systems have the
same transition kernel for all $x_0\in\mathbb R^p$,
$v\in\mathbb R^q$ and $h>0$.
This completes the proof.
\end{proof}

Proposition~\ref{prop:structural_identifiability} shows that the drift parameters are uniquely identifiable, whereas the diffusion parameters are identifiable only up to a common sign. This ambiguity arises from the symmetry of Brownian motion, since $W$ and $-W$ have the same distribution.


In practice, the transition kernel is unknown, and the system parameters are to be identified from discrete-time observations along a single trajectory. We consider a single trajectory of system \eqref{stoch_system} observed at equally spaced sampling instants $t_k=kh_n$, $k=0,1,\ldots,n$,
where $h_n>0$ is the sampling interval and
$T_n=nh_n$ is the observation horizon.
The observed data are denoted by
$\mathcal D_n=(\{X_k\}_{k=0}^n, \{u_k\}_{k=0}^{n-1})$. The control input is held at $u_k$ over each sampling interval, i.e.,
\[
u(t)=u_k,\; t\in[t_k,t_{k+1}),\; k=0,\ldots,n-1.
\]
By the definition of $\mathcal U$, $u_k$ is $\mathcal F_{t_k}$-measurable. The objective of this work is to identify the drift parameters $(A_0,B_0)$ and the diffusion parameters $(C_0,D_0)$ up to a common sign from $\mathcal D_n$, and to characterize the effects of the sampling interval and observation horizon on the estimation accuracy.

\begin{remark}
\label{rem:distribution_equivalence}
By the independence of Brownian increments,
\[
\mathbb P(X_{k+1}\in E\mid\mathcal F_{t_k})=P_{h_n}^{0}(X_k,u_k;E),\;\forall E\in\mathcal B(\mathbb R^p)
\]
where $P_h^0$ denotes the transition kernel
of system \eqref{stoch_system}.
By Proposition~\ref{prop:structural_identifiability},
the parameter pairs $(C_0,D_0)$ and $(-C_0,-D_0)$
induce the same joint distribution of $\mathcal D_n$
under the same initial distribution and control
policy based on the observed history. Moreover, \eqref{eq:kernel_first} and \eqref{eq:kernel_second} show that the leading terms of the conditional first and second moments of the state increments depend on the drift and diffusion parameters, respectively. These two moment relations provide the basis for the
two-stage estimation procedure developed in Section~3.
\end{remark}

\section{A Two-Stage Least-Squares Estimation Framework}

\begin{figure}[htbp]
    \centering
    \includegraphics[width=0.9\linewidth]{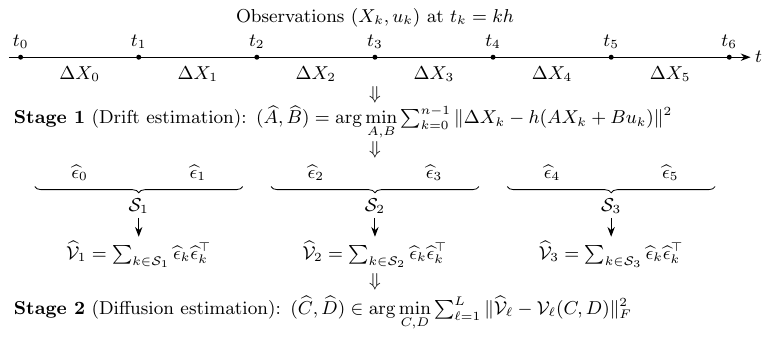}
    \caption{Illustration of the proposed TS-LS with $n=6$, $m=2$, and $L=3$.}
    \label{fig:identification}
\end{figure}

In this section, we develop a \textbf{direct but effective} TS-LS estimation framework for parameter identification in stochastic linear systems with multiplicative noise (Fig. \ref{fig:identification}). This strategy decouples the estimation problem by first estimating the drift parameters and subsequently identifying the diffusion parameters using a residual-based approach.

\subsection{Drift parameter estimation}
\label{subsubsec:drift_estimation}

For the sampled trajectory, the relationship between consecutive discrete-time observations can be expressed using the Euler-Maruyama discretization with a remainder term as
\begin{equation}
\label{eq:sampled_exact}
\Delta X_k=\Theta^\top\phi_k+\epsilon_k+R_k,
\end{equation}
where $\Delta W_k=W(t_{k+1})-W(t_k)\sim\mathcal N(0,h_n)$ and
\begin{equation}
\label{par_def}
\begin{aligned}
&\Delta X_{k} := X_{k+1}-X_k, \;\Theta := [A_0, B_0]^\top,\;Z_k:=[X_k^\top,u_k^\top]^\top,\\
&\phi_k := [(h_n X_k)^\top, (h_n u_k)^\top]^\top,\;\epsilon_k := (C_0X_k + D_0u_k) \Delta W_k,\\
&\scalebox{0.85}{$\displaystyle
R_k:=\int_{t_k}^{t_{k+1}}A_0(x(s)-X_k)\,ds+\int_{t_k}^{t_{k+1}}C_0(x(s)-X_k)\,dW(s).$}
&\end{aligned}
\end{equation}
Given the random sample $\mathcal{D}_n = \{(X_k, u_k)\}_{k=0}^n$, the least-squares estimator for the drift parameters is given by:
\begin{equation}\label{solu1}
\widehat{\Theta}_n=\Big[\widehat{A}_n,\widehat{B}_n\Big]^\top = (\mathbf{X}^\top \mathbf{X})^{-1}\mathbf{X}^{\top}\Delta \mathbf{X},
\end{equation}
where the design matrix $\mathbf{X} \in \mathbb{R}^{n \times (p+q)}$ and the response matrix $\Delta \mathbf{X} \in \mathbb{R}^{n \times p}$ are constructed by stacking the transposed observations:
\begin{equation}
\label{X_delX}
\begin{aligned}
&\mathbf{X} = \begin{bmatrix}
h_n X^\top_{0} & h_n u^\top_{0} \\
h_n X^\top_{1} & h_n u^\top_{1} \\
\vdots & \vdots \\
h_n X^\top_{n-1} & h_n u^\top_{n-1}
\end{bmatrix}, \Delta \mathbf{X} = \begin{bmatrix}
\Delta X^\top_{0} \\
\Delta X^\top_{1} \\
\vdots \\
\Delta X^\top_{n-1}
\end{bmatrix}
\end{aligned}.
\end{equation}


\subsection{Diffusion parameter estimation}
\label{subsubsec:diffusion_estimation}

The estimation of the diffusion parameters relies on second order statistics, since the diffusion coefficients enter the conditional covariance of $\epsilon_k$ while its conditional mean is zero. Let $\Psi_0=[C_0,D_0]^\top\in\mathbb R^{(p+q)\times p}$ and $\Psi=[C,D]^\top$ denote the true and candidate diffusion parameter matrices, respectively. Given the drift estimates $(\widehat A_n,\widehat B_n)$ obtained in the first stage, we construct the empirical residuals $\widehat{\epsilon}_k$ to approximate the noise term $\epsilon_k$,
\begin{equation}
\label{hateps}
\widehat{\epsilon}_k := \Delta X_{k} - (\widehat A_n X_k + \widehat B_n u_k)h_n, \; k = 0,1,\ldots,n-1.
\end{equation}
The theoretical conditional covariance of $\epsilon_k$ is
\begin{equation}
\label{sigmak}
\begin{aligned}
\Lambda_k(\Psi_0) :&=\mathbb{E}[\epsilon_k \epsilon_k^\top \mid \mathcal{F}_{t_k}] \\
&= h_n (C_0X_k + D_0u_k)(C_0X_k + D_0u_k)^{\top}.
\end{aligned}
\end{equation}
For any candidate diffusion parameter matrix
$\Psi$, define $\Lambda_k(\Psi):=h_n\Psi^\top Z_kZ_k^\top\Psi.$ A natural approach is to estimate the diffusion parameters by matching the empirical and theoretical covariance matrices over the entire observation horizon. In this case, the aggregated theoretical covariance takes the form
\[
\sum_{k=0}^{n-1}\Lambda_k(\Psi)
=\Psi^\top\left(h_n\sum_{k=0}^{n-1}
Z_kZ_k^\top\right)\Psi.
\]
However, this symmetric $p\times p$ matrix contains
only $p(p+1)/2$ distinct entries, whereas the
diffusion matrices $C$ and $D$ contain $p(p+q)$
unknown parameters. Thus, matching a single
aggregated covariance matrix is generally
insufficient to identify the diffusion parameters.

To obtain multiple covariance relations, we partition the observation horizon into $L$ non-overlapping segments, each consisting of $m$ consecutive sampling intervals, where $m\geq 1$ and $n=mL$. 
Let $\mathcal S_\ell:=\{(\ell-1)m,\ldots,\ell m-1\}$ denote the index set of the $\ell$-th segment, $\ell=1,\ldots,L$. The aggregated theoretical covariance for the $\ell$-th segment is
\begin{equation}
\label{V_l}
\mathcal{V}_\ell(\Psi_0) := \sum_{k \in \mathcal S_\ell} \Lambda_k(\Psi_0).
\end{equation}
To express $\mathcal{V}_\ell(\Psi_0)$ in a compact matrix form, define $\mathcal{M}_\ell:=
h_n\sum_{k\in\mathcal{S}_\ell}Z_kZ_k^\top.$ Then, for any candidate diffusion parameter matrix $\Psi$, the corresponding theoretical covariance is
\[
\mathcal{V}_\ell(\Psi):=
\Psi^\top\mathcal{M}_\ell\Psi.
\]
The empirical covariance for the $\ell$-th segment is computed as
\begin{equation}
\label{hatV_l}
\widehat{\mathcal{V}}_\ell = \sum_{k \in \mathcal S_\ell} \widehat{\epsilon}_k \widehat{\epsilon}_k^\top,
\end{equation}
where $\widehat{\epsilon}_k$ is defined in \eqref{hateps}. Therefore, the diffusion parameters are estimated
by minimizing the sum of squared Frobenius norms of the differences between the empirical and theoretical covariances,
\begin{equation}
\label{mse2}
\widehat{\Psi}_L:=\begin{bmatrix} \widehat{C}^\top_L \\ \widehat{D}^\top_L \end{bmatrix} \in \arg\min_{\Psi} \sum_{\ell=1}^{L} \left\|\widehat{\mathcal{V}}_\ell - \Psi^\top \mathcal{M}_\ell \Psi\right\|_F^2.
\end{equation}
The objective function in \eqref{mse2} is a quartic polynomial in the entries of $\Psi$. The estimator $\widehat{\Psi}_L$ satisfies the first-order necessary condition
\begin{equation}
\label{equ2}
\sum_{\ell=1}^{L}
\mathcal{M}_\ell\widehat{\Psi}_L
\left(
\widehat{\Psi}_L^\top
\mathcal{M}_\ell\widehat{\Psi}_L
-\widehat{\mathcal{V}}_\ell
\right)=0.
\end{equation}

\subsection{Identifiability of system parameters}

In this subsection, we investigate the conditions under which the proposed estimation framework preserves the identifiability properties established in Proposition~\ref{prop:structural_identifiability}. For the drift parameters, the least-squares estimator in \eqref{solu1} is uniquely determined if $\sum_{k=0}^{n-1}Z_kZ_k^\top\succ0.$ This condition holds with probability approaching one under Assumption~\ref{assu2}. For the diffusion parameters, in view of Proposition~\ref{prop:structural_identifiability}, we define the equivalence class of $\Psi_0$ as
\begin{equation}
\label{eq:equivalence_class}
[\Psi_0]:=\{\Psi_0,-\Psi_0\}.
\end{equation}
The following proposition establishes a sufficient condition for the identifiability of $[\Psi_0]$ from the sampled data.

\begin{proposition}
\label{prop:diffusion_identifiability}
Suppose that
\begin{equation}
\label{eq:diffusion_identifiability}
\operatorname{span}\{\mathcal M_1,\ldots,
\mathcal M_L\}=\mathbb S^{p+q},
\end{equation}
where $\mathbb S^{p+q}$ denotes the space of
real symmetric $(p+q)\times(p+q)$ matrices.
Then, for any $\Psi\in\mathbb R^{(p+q)\times p}$,
\begin{equation}
\label{eq:covariance_equivalence}
\mathcal V_\ell(\Psi)=\mathcal V_\ell(\Psi_0),
\; \ell=1,\ldots,L,
\end{equation}
if and only if $\Psi\in[\Psi_0]$.
\end{proposition}

\begin{proof}
The sufficiency follows directly from the
quadratic form of $\mathcal V_\ell(\Psi)$.
For necessity, suppose that
\eqref{eq:covariance_equivalence} holds.
By \eqref{eq:diffusion_identifiability},
any $M\in\mathbb S^{p+q}$ can be expressed as
a linear combination of
$\mathcal M_1,\ldots,\mathcal M_L$.
Then,
\[
\Psi^\top M\Psi=\Psi_0^\top M\Psi_0,
\quad \forall M\in\mathbb S^{p+q}.
\]
In particular, taking $M=zz^\top$ gives
\[
\Psi^\top zz^\top\Psi
=\Psi_0^\top zz^\top\Psi_0,
\quad \forall z\in\mathbb R^{p+q}.
\]
By the same argument as in the proof of
Proposition~\ref{prop:structural_identifiability},
we obtain $\Psi=\pm\Psi_0$.
\end{proof}

\begin{remark}
\label{rem:identifiability}
Condition \eqref{eq:diffusion_identifiability} can be verified directly from the observed data. Let $\mathcal G_L:=[\operatorname{vec}(\mathcal M_1),
\ldots,\operatorname{vec}(\mathcal M_L)]^\top$.
Then \eqref{eq:diffusion_identifiability} holds
if and only if
\[
\operatorname{rank}(\mathcal G_L)
=\frac{(p+q)(p+q+1)}{2}.
\]
In particular, this requires
$L\geq(p+q)(p+q+1)/2$.
\end{remark}
We next examine whether the excitation condition
for drift estimation is sufficient for identifying
the diffusion parameters. Consider an example of the scalar case $p=q=1$ with the feedback control $u_k=\eta_kX_k$, where $\{\eta_k\}$ are independent and identically
distributed random variables, independent of the
initial state and the Brownian motion, with $\mathbb P(\eta_k=1)=\mathbb P(\eta_k=-1)=1/2.$ Then,
\[
Z_kZ_k^\top
=X_k^2\begin{pmatrix}
1&\eta_k\\
\eta_k&1
\end{pmatrix},\;\det\left(\sum_{k=0}^{n-1}Z_kZ_k^\top\right)
=4\left(\sum_{k:\eta_k=1}X_k^2\right)
\left(\sum_{k:\eta_k=-1}X_k^2\right).
\]
Thus, the excitation condition for drift estimation
holds whenever both sums are positive.
However, since $\eta_k^2=1$, we have
\[
\begin{aligned}
(CX_k+Du_k)^2
=(C^2+2CD\eta_k+D^2)X_k^2=(DX_k+Cu_k)^2.
\end{aligned}
\]
Thus, for $C\neq\pm D$, the two parameter pairs $(C,D)$ and $(D,C)$ have the same theoretical covariance on each segment. This example shows that the excitation condition for drift estimation is insufficient to identify the diffusion parameters up to a common sign.

Conversely, we show that the excitation condition
\eqref{eq:diffusion_identifiability} for diffusion
estimation implies $\sum_{k=0}^{n-1}Z_kZ_k^\top\succ0.$ Suppose, to the contrary, that
$\sum_{k=0}^{n-1}Z_kZ_k^\top$ is singular.
Then there exists a nonzero vector
$w\in\mathbb R^{p+q}$ such that
\[
0=w^\top\left(\sum_{k=0}^{n-1}Z_kZ_k^\top\right)w
=\sum_{k=0}^{n-1}(w^\top Z_k)^2.
\]
Since each summand is nonnegative, we have
$w^\top Z_k=0$ for all $k=0,\ldots,n-1$.
By the definition of $\mathcal M_\ell$,
\[
w^\top\mathcal M_\ell w
=h_n\sum_{k\in\mathcal S_\ell}(w^\top Z_k)^2
=0,\quad \ell=1,\ldots,L.
\]
On the other hand, by
\eqref{eq:diffusion_identifiability}, there exist
$\alpha_1,\ldots,\alpha_L\in\mathbb R$ such that $I_{p+q}=\sum_{\ell=1}^L\alpha_\ell\mathcal M_\ell.$ 
Then, $\|w\|^2=w^\top I_{p+q}w
=\sum_{\ell=1}^L\alpha_\ell
w^\top\mathcal M_\ell w=0,$ which contradicts $w\neq0$.

\section{Theoretical guarantees}
\label{subsec:theoretical_results}

In this section, we establish the consistency and asymptotic normality of the proposed estimators and characterize the effects of the sampling interval and observation horizon on their estimation accuracy.

\subsection{Convergence of Drift Estimators}

We impose the following moment and persistence of excitation conditions.
\begin{assumption}
\label{ass:smoothness}
For some integer $r\geq 12$,
\[
\sup_n\sup_{0\le t\le T_n}\mathbb E[\|x(t)\|^r+\|u(t)\|^r]<\infty.
\]
\end{assumption}
\begin{assumption}
\label{assu2}
The normalized Gram matrix satisfies
\begin{equation}\label{sigma_phi}
S_n:=\frac1{nh_n^2}\sum_{k=0}^{n-1}\phi_k\phi_k^\top
=\frac1n\sum_{k=0}^{n-1}Z_k Z_k^\top
\xrightarrow{p}\Sigma_\phi,
\end{equation}
where $\Sigma_\phi\in\mathbb S^{p+q}$ is a deterministic positive definite matrix.
\end{assumption}


\begin{theorem}
\label{thm:drift_consistency}
Under Assumptions~\ref{ass:smoothness}
and~\ref{assu2}, for \(0<h_n\leq1\), the estimator in \eqref{solu1} satisfies
\begin{equation}
\label{eq:drift_rate}
\|\widehat\Theta_n-\Theta\|_F
=O_p\left(\frac{1}{\sqrt{T_n}}+h_n\right).
\end{equation}
In particular, if $h_n\to0$ and $T_n\to\infty$
as $n\to\infty$, then
$\widehat\Theta_n\xrightarrow{p}\Theta.$ Furthermore, if $S_n\xrightarrow{\mathrm{a.s.}}\Sigma_\phi$,
$h_n\to0$, and $\sum_{n=1}^{\infty}T_n^{-r/4}<\infty$,
then $\widehat\Theta_n\xrightarrow{a.s.}\Theta.$ 

\end{theorem}
\begin{proof}
On the event $\{S_n\succ0\}$, it follows from
\eqref{eq:sampled_exact} and \eqref{solu1} that
\begin{equation}\label{eq:drift_decomposition}
\begin{aligned}
\widehat\Theta_n-\Theta=(nh_n^2S_n)^{-1}h_n
\sum_{k=0}^{n-1}Z_k(\epsilon_k+R_k)^\top=S_n^{-1}(H_n+E_n),\\
\end{aligned}
\end{equation}
where $H_n:=\frac1{T_n}\sum_kZ_k\epsilon_k^\top$ and 
$E_n:=\frac1{T_n}\sum_kZ_kR_k^\top.$ Let $\mathbb E_k:=\mathbb E[\cdot\mid\mathcal F_{t_k}]$. Throughout the proof, $K$ denotes a generic positive
constant independent of $n$ and $k$. 
For $2\le a\le r$ and $0\le s\le h_n\le1$, by H\"older's inequality and the Burkholder-Davis-Gundy inequality, we have
\[
\begin{aligned}
&\mathbb E_k\|x(t_k+s)-X_k\|^a\\
\leq & Ks^{a-1}\int_{t_k}^{t_k+s}
\mathbb E_k\|A_0x(v)+B_0u_k\|^a\,dv+K\mathbb E_k\left(
\int_{t_k}^{t_k+s}\|C_0x(v)+D_0u_k\|^2\,dv
\right)^{a/2}\\
\leq & Ks^{a-1}\int_{t_k}^{t_k+s}
\mathbb E_k\|A_0x(v)+B_0u_k\|^a\,dv+Ks^{a/2-1}\int_{t_k}^{t_k+s}
\mathbb E_k\|C_0x(v)+D_0u_k\|^a\,dv\\
\le & K s^{a/2-1}\int_0^s
\mathbb E_k(\|x(t_k+v)\|^a+\|u_k\|^a)\,dv,\\
\end{aligned}
\]
where the last inequality follows from $s\leq1$.
Since
\[
\|x(t_k+v)\|^a
\leq 2^{a-1}\left(
\|x(t_k+v)-X_k\|^a+\|X_k\|^a\right),
\]
we obtain
\[
\begin{aligned}
\mathbb E_k\|x(t_k+s)-X_k\|^a
\leq Ks^{a/2}(1+\|Z_k\|^a)+K\int_0^s
\mathbb E_k\|x(t_k+v)-X_k\|^a\,dv.
\end{aligned}
\]
By Gronwall's inequality,
\[
\begin{aligned}
\mathbb E_k\|x(t_k+s)-X_k\|^a
\leq Ks^{a/2}(1+\|Z_k\|^a)e^{Ks}\leq Ks^{a/2}(1+\|Z_k\|^a).
\end{aligned}
\]
Taking conditional expectations given $\mathcal F_{t_k}$, we have
\[
\begin{aligned}
\mathbb E_k[x(t_k+s)-X_k]&=\int_0^s
\left(A_0\mathbb E_k[x(t_k+v)]+B_0u_k\right)dv\\
&=s(A_0X_k+B_0u_k)
+A_0\int_0^s\mathbb E_k[x(t_k+v)-X_k]\,dv.
\end{aligned}
\]
It follows that
\[
\begin{aligned}
&\|\mathbb E_k[x(t_k+s)-X_k]\|\leq s\|A_0X_k+B_0u_k\|+\|A_0\|_F\int_0^s
\|\mathbb E_k[x(t_k+v)-X_k]\|\,dv.
\end{aligned}
\]
Applying Gronwall's inequality again, we obtain
\[
\begin{aligned}
\|\mathbb E_k[x(t_k+s)-X_k]\|
\leq s\|A_0X_k+B_0u_k\|e^{\|A_0\|_Fs}\leq Ks(1+\|Z_k\|).
\end{aligned}
\]


We now estimate the discretization error $R_k$.
By \eqref{par_def}, H\"older's inequality and
the Burkholder--Davis--Gundy inequality, we have
\[
\begin{aligned}
&\mathbb E_k\|R_k\|^a \\
\leq &K\mathbb E_k\left\|
\int_{t_k}^{t_{k+1}}A_0(x(s)-X_k)\,ds
\right\|^a+K\mathbb E_k\left\|
\int_{t_k}^{t_{k+1}}C_0(x(s)-X_k)\,dW(s)
\right\|^a\\
\leq & Kh_n^{a-1}\int_0^{h_n}
\mathbb E_k\|x(t_k+s)-X_k\|^a\,ds+Kh_n^{a/2-1}\int_0^{h_n}
\mathbb E_k\|x(t_k+s)-X_k\|^a\,ds\\
\leq & K(h_n^{a-1}+h_n^{a/2-1})
(1+\|Z_k\|^a)\int_0^{h_n}s^{a/2}\,ds\\
\leq & K(h_n^{3a/2}+h_n^a)(1+\|Z_k\|^a).
\end{aligned}
\]
Moreover, since the stochastic integral in $R_k$
has zero conditional expectation, we obtain
\[
\begin{aligned}
\|\mathbb E_kR_k\|
&=\left\|A_0\int_0^{h_n}
\mathbb E_k[x(t_k+s)-X_k]\,ds\right\|\\
&\leq\|A_0\|_F\int_0^{h_n}
\|\mathbb E_k[x(t_k+s)-X_k]\|\,ds\\
&\leq K(1+\|Z_k\|)\int_0^{h_n}s\,ds\leq Kh_n^2(1+\|Z_k\|).
\end{aligned}
\]
Since $h_n\leq1$, we have
\begin{equation}\label{eq:drift_bounds}
\begin{aligned}
\mathbb E_k\|R_k\|^a
&\leq Kh_n^a(1+\|Z_k\|^a),\;
\|\mathbb E_kR_k\|
\leq Kh_n^2(1+\|Z_k\|).
\end{aligned}
\end{equation}


Let $\mu_k:=\mathbb E_k R_k$ and decompose
$E_n=U_n+B_n$, where
\[
U_n:=\frac{1}{T_n}\sum_k Z_k(R_k-\mu_k)^\top,
\;
B_n:=\frac{1}{T_n}\sum_k Z_k\mu_k^\top.
\]
Since $Z_k$ is $\mathcal F_{t_k}$-measurable and
$\mathbb E_k\epsilon_k=\mathbb E_k(R_k-\mu_k)=0$,
both $\{Z_k\epsilon_k^\top\}$ and
$\{Z_k(R_k-\mu_k)^\top\}$ are martingale
difference sequences. By orthogonality and
Assumption~\ref{ass:smoothness},
\[
\begin{aligned}
\mathbb E\|H_n\|_F^2
&=\frac1{T_n^2}\sum_{k=0}^{n-1}
\mathbb E\|Z_k\epsilon_k^\top\|_F^2=\frac1{T_n^2}\sum_{k=0}^{n-1}
\mathbb E\left[\|Z_k\|^2
\mathbb E_k\|\epsilon_k\|^2\right]\\
&=\frac{h_n}{T_n^2}\sum_{k=0}^{n-1}
\mathbb E\left[\|Z_k\|^2
\|C_0X_k+D_0u_k\|^2\right]\\
&\leq\frac{Kh_n}{T_n^2}
\sum_{k=0}^{n-1}\mathbb E\|Z_k\|^4\leq\frac{Knh_n}{T_n^2}
=\frac K{T_n}.
\end{aligned}
\]
Similarly, by \eqref{eq:drift_bounds},
\[
\begin{aligned}
\mathbb E\|U_n\|_F^2
&=\frac1{T_n^2}\sum_{k=0}^{n-1}
\mathbb E\left[\|Z_k\|^2
\mathbb E_k\|R_k-\mu_k\|^2\right]\leq\frac1{T_n^2}\sum_{k=0}^{n-1}
\mathbb E\left[\|Z_k\|^2
\mathbb E_k\|R_k\|^2\right]\\
&\leq\frac{Kh_n^2}{T_n^2}
\sum_{k=0}^{n-1}
\mathbb E\left[\|Z_k\|^2(1+\|Z_k\|^2)\right]\leq\frac{Knh_n^2}{T_n^2}
=\frac{Kh_n}{T_n}.
\end{aligned}
\]
Moreover, by \eqref{eq:drift_bounds},
\[
\begin{aligned}
\|B_n\|_F
\leq \frac{Kh_n^2}{T_n}
\sum_k\|Z_k\|(1+\|Z_k\|)\leq Kh_n\left(1+\frac1n
\sum_{k=0}^{n-1}\|Z_k\|^2\right) = Kh_n(1+\operatorname{tr}(S_n)).
\end{aligned}
\]
By Chebyshev's inequality and \eqref{sigma_phi},
\[
H_n=O_p(T_n^{-1/2}),\quad
U_n=O_p\left(\sqrt{h_n/T_n}\right),\quad
B_n=O_p(h_n).
\]
Since $S_n\xrightarrow{p}\Sigma_\phi\succ0$,
the continuous mapping theorem gives
$S_n^{-1}\xrightarrow{p}\Sigma_\phi^{-1}$.
Combining the above estimates with
\eqref{eq:drift_decomposition}, we obtain
\[
\|\widehat\Theta_n-\Theta\|_F
=O_p\left(
\frac1{\sqrt{T_n}}+\sqrt{\frac{h_n}{T_n}}+h_n
\right)=O_p\left(T_n^{-1/2}+h_n\right),
\]
where the last equality follows from $h_n\leq1$. 
The consistency follows immediately when
$h_n\to0$ and $T_n\to\infty$.

To establish strong consistency, we take $a=r/2$. By Assumption~\ref{ass:smoothness} and
\eqref{eq:drift_bounds}, we have
\[
\begin{aligned}
\mathbb E\|Z_k\epsilon_k^\top\|_F^a
&=\mathbb E\left[\|Z_k\|^a
\|C_0X_k+D_0u_k\|^a
\mathbb E_k|\Delta W_k|^a\right]\\
&\leq Kh_n^{a/2}\mathbb E\|Z_k\|^{2a}=Kh_n^{a/2}\mathbb E\|Z_k\|^r\leq Kh_n^{a/2}.
\end{aligned}
\]
Moreover, by the conditional Jensen inequality,
\[
\begin{aligned}
\mathbb E_k\|R_k-\mu_k\|^a
&\leq2^{a-1}\left(
\mathbb E_k\|R_k\|^a+\|\mu_k\|^a\right)\\
&\leq2^a\mathbb E_k\|R_k\|^a.
\end{aligned}
\]
It follows from \eqref{eq:drift_bounds} that
\[
\begin{aligned}
\mathbb E\|Z_k(R_k-\mu_k)^\top\|_F^a&=\mathbb E\left[\|Z_k\|^a
\mathbb E_k\|R_k-\mu_k\|^a\right]\\
&\leq Kh_n^a\mathbb E\left[
\|Z_k\|^a(1+\|Z_k\|^a)\right]\leq Kh_n^a(1+\mathbb E\|Z_k\|^r)\leq Kh_n^a.
\end{aligned}
\]
For either martingale difference sequence $M_k$,
by the Burkholder-Davis-Gundy inequality and
Jensen's inequality, we have
\[
\mathbb E\Big\|\sum_k M_k\Big\|_F^a
\leq K\mathbb E\left(
\sum_{k=0}^{n-1}\|M_k\|_F^2\right)^{a/2} \leq Kn^{a/2-1}\sum_k\mathbb E\|M_k\|_F^a.
\]
Consequently,
\[
\begin{aligned}
&\mathbb E\|H_n\|_F^a \leq\frac{Kn^{a/2-1}}{T_n^a}
\sum_{k=0}^{n-1}\mathbb E\|Z_k\epsilon_k^\top\|_F^a \leq KT_n^{-a/2},\\
& \mathbb E\|U_n\|_F^a\leq\frac{Kn^{a/2-1}}{T_n^a}
\sum_{k=0}^{n-1}
\mathbb E\|Z_k(R_k-\mu_k)^\top\|_F^a \leq Kn^{-a/2},
\end{aligned}
\]
By Markov's inequality, for any $\varepsilon>0$,
\[
\begin{aligned}
\sum_{n=1}^{\infty}
\mathbb P(\|H_n+U_n\|_F>\varepsilon)
\leq{}\frac{K}{\varepsilon^{r/2}}
\sum_{n=1}^{\infty}
(T_n^{-r/4}+n^{-r/4})<\infty.
\end{aligned}
\]
It follows from the Borel--Cantelli lemma that
$H_n+U_n\xrightarrow{\mathrm{a.s.}}0$.
Moreover, since $h_n\to0$ and
$S_n\xrightarrow{\mathrm{a.s.}}\Sigma_\phi\succ0$,
we have
\[
B_n\xrightarrow{\mathrm{a.s.}}0,\quad
S_n^{-1}\xrightarrow{\mathrm{a.s.}}\Sigma_\phi^{-1}.
\]
Therefore, by \eqref{eq:drift_decomposition},
$\widehat\Theta_n\xrightarrow{\mathrm{a.s.}}\Theta$.
\end{proof}



We next establish the asymptotic normality of the drift parameter estimator. Let
\[
\eta:=\operatorname{vec}(\Theta),\;
\widehat\eta_n:=\operatorname{vec}(\widehat\Theta_n).
\]
To characterize the asymptotic covariance of $\widehat\eta_n$, we impose the following additional
assumption.
\begin{assumption}
\label{ass:drift_cov}
The normalized conditional covariance matrix satisfies
\begin{equation}\label{eq:drift_bracket}
\mathcal Q_n:=
\frac1{T_n}\sum_{k=0}^{n-1}
\Lambda_k(\Psi_0)\otimes(Z_kZ_k^\top)
\xrightarrow{p}\mathcal Q,
\end{equation}
where $\mathcal Q$ is a deterministic positive
semidefinite matrix and $\Lambda_k(\Psi_0)$ is
defined in \eqref{sigmak}.
\end{assumption}

\begin{theorem}
\label{thm:drift_normality}
Under Assumptions~\ref{ass:smoothness},
\ref{assu2}, and~\ref{ass:drift_cov}, 
suppose that $T_n\to\infty$ and $nh_n^3\to0$ as $n\to\infty$. Then
\[
\sqrt{T_n}\,(\widehat{\eta}_n-\eta)
\xrightarrow{d}
\mathcal N\!\left(0,(I_p\otimes\Sigma_\phi)^{-1}\mathcal Q
(I_p\otimes\Sigma_\phi)^{-1}\right),
\]
where $\Lambda_k$ is defined in \eqref{sigmak} and $\Sigma_\phi$ is defined in \eqref{sigma_phi}.
\end{theorem}
\begin{proof}
Let $\xi_k:=\epsilon_k\otimes Z_k$. Using the identity
$\operatorname{vec}(ABC)=(C^\top\otimes A)\operatorname{vec}(B)$, we obtain from \eqref{eq:drift_decomposition} that
\[
\begin{aligned}
\sqrt{T_n}(\widehat\eta_n-\eta)
=(I_p\otimes S_n)^{-1}
\left[\frac1{\sqrt{T_n}}\sum_k\xi_k
+\sqrt{T_n}\,\mathrm{vec}(E_n)\right].\\
\end{aligned}
\]
By the proof of Theorem~\ref{thm:drift_consistency}
and the condition $nh_n^3\to0$, we have
$$
\sqrt{T_n}\|E_n\|_F \leq\sqrt{T_n}\|U_n\|_F
+\sqrt{T_n}\|B_n\|_F=O_p(\sqrt{h_n}+\sqrt{T_n}h_n)=o_p(1).$$
Since $Z_k$ is $\mathcal F_{t_k}$-measurable and $\mathbb E_k[\epsilon_k]=0$, the normalized sequence
$\{\xi_k/\sqrt{T_n}\}_{k=0}^{n-1}$ forms a martingale difference array. Moreover,
\[
\begin{aligned}
\mathbb E_k[\xi_k\xi_k^\top]
&=\mathbb E_k[(\epsilon_k\epsilon_k^\top)
\otimes(Z_kZ_k^\top)] =\Lambda_k(\Psi_0)\otimes(Z_kZ_k^\top).
\end{aligned}
\]
Thus, by Assumption~\ref{ass:drift_cov},
\[
\frac1{T_n}\sum_k
\mathbb E_k[\xi_k\xi_k^\top]
=\mathcal Q_n\xrightarrow{p}\mathcal Q.
\]
By Assumption~\ref{ass:smoothness} and $\mathbb E_k[(\Delta W_k)^4]=3h_n^2$, we have
\[
\begin{aligned}
\mathbb E_k\|\xi_k\|^4 =\|Z_k\|^4\mathbb E_k\|\epsilon_k\|^4=3h_n^2\|Z_k\|^4\|C_0X_k+D_0u_k\|^4\leq Kh_n^2\|Z_k\|^8.
\end{aligned}
\]
Consequently, for any $\varepsilon>0$,
\[
\begin{aligned}
\frac1{T_n}\sum_{k=0}^{n-1}
\mathbb E_k\left[
\|\xi_k\|^2
\mathbf 1_{\{\|\xi_k\|>\varepsilon\sqrt{T_n}\}}
\right]&\leq\frac1{\varepsilon^2T_n^2}
\sum_{k=0}^{n-1}\mathbb E_k\|\xi_k\|^4\leq\frac{Kh_n^2}{\varepsilon^2T_n^2}
\sum_{k=0}^{n-1}\|Z_k\|^8\\
&=\frac{K}{\varepsilon^2n}
\left(\frac1n\sum_{k=0}^{n-1}\|Z_k\|^8\right)
\xrightarrow{p}0,
\end{aligned}
\]
where the convergence follows from
Assumption~\ref{ass:smoothness} and Markov's
inequality. Thus, the conditional Lindeberg
condition is satisfied. By the martingale central limit theorem \cite[Theorem~2.3]{Hausler2024},
\[
\frac1{\sqrt{T_n}}\sum_k\xi_k
\xrightarrow{d}\mathcal N(0,\mathcal Q).
\]
The conclusion follows from \eqref{sigma_phi}
and Slutsky's theorem.
\end{proof}



\subsection{Convergence of Diffusion Estimators}
Based on the asymptotic properties of the first-stage drift estimator, we now focus on the theoretical guarantees for the second-stage diffusion estimator $\widehat{\Psi}_L$.

\begin{assumption}
\label{assu3}
The normalized Gram matrix satisfies
\begin{equation}\label{eq:quadratic_design}
\frac{1}{Lm^2h_n^2}\mathcal G_L^\top\mathcal G_L
\xrightarrow{p}\Sigma_{\mathcal M},
\end{equation}
where $\mathcal G_L$ is defined in
Remark~\ref{rem:identifiability} and
$\Sigma_{\mathcal M}$ is a deterministic positive
semidefinite matrix satisfying
\[
\operatorname{rank}(\Sigma_{\mathcal M})
=\frac{(p+q)(p+q+1)}{2}.
\]
\end{assumption}



\begin{assumption}
\label{assum:regularity}
For any $i,j\in\mathcal S_\ell$ with $i<j$,
let
\[
G_{ij}(y):=\mathbb E[Z_jZ_j^\top
\mid\mathcal F_{t_i},X_{i+1}=y].
\]
Assume that $G_{ij}$ is twice continuously
differentiable with respect to $y$ and satisfies
\[
\|\nabla G_{ij}(y)\|+\|\nabla^2G_{ij}(y)\|
\leq c(1+\|y\|),
\; y\in\mathbb R^p,
\]
almost surely, where $c>0$ is independent of
$n$, $i$, and $j$.
\end{assumption}

Similar to Assumption~\ref{assu2} for drift estimation, Assumption~\ref{assu3} imposes a persistence of excitation condition for diffusion estimation. Assumption~\ref{assum:regularity} is introduced to control the dependence between regressors and noise increments within each segment. In particular, for $i,j\in\mathcal S_\ell$ with $i<j$, the regressor $Z_j$ may depend on $\Delta W_i$ through the system dynamics and the applied control law. The differentiability of $G_{ij}$ allows us to quantify this dependence by a Taylor expansion around $X_i$, as shown in the proof of Lemma~\ref{lem:cross_term}. When \(m=1\), Assumption \ref{assum:regularity} is automatically satisfied.

To analyze the estimation error in the second
stage, we first consider the residuals computed
using the true drift parameters, i.e., $\epsilon_i^*:=\Delta X_i-h_n\Theta^\top Z_i
=\epsilon_i+R_i.$ Define the normalized covariance error by $N_i:=\frac1{h_n}
\left(\epsilon_i^*(\epsilon_i^*)^\top
-\Lambda_i(\Psi_0)\right).$ 
Since
$\frac{\mathcal M_\ell}{mh_n}
\otimes\left(\frac1m\sum_{i\in\mathcal S_\ell}N_i\right)=\frac1{m^2}\sum_{i,j\in\mathcal S_\ell}
Z_jZ_j^\top\otimes N_i$, we first establish a bound in the following.
\begin{lemma}
\label{lem:cross_term}
Under Assumptions~\ref{ass:smoothness}
and~\ref{assum:regularity}, for any
$i,j\in\mathcal S_\ell$ and $0<h_n\leq1$,
we have
\begin{equation}
\label{eq:cross_term_bound}
\mathbb E\left\|
\mathbb E_i[Z_jZ_j^\top\otimes N_i]
\right\|_F\leq Kh_n,
\end{equation}
where $\mathbb E_i[\cdot]
:=\mathbb E[\cdot\mid\mathcal F_{t_i}]$ and $K>0$ is independent of $n$, $i$, and $j$.
\end{lemma}

\begin{proof}
Let $h=h_n$ and $Y_s=x(t_i+s)-X_i$ for $0\leq s\leq h$. By the proof of Theorem~\ref{thm:drift_consistency},
for $0\leq s\leq h_n\leq1$ and $2\leq a\leq r$, we have
\[
\begin{aligned}
\|\mathbb E_i[x(t_i+s)-X_i]\|
&\leq Ks(1+\|Z_i\|),\\
\mathbb E_i\|x(t_i+s)-X_i\|^a
&\leq Ks^{a/2}(1+\|Z_i\|^a).
\end{aligned}
\]
We first estimate $\mathbb E_iN_i$.
By \eqref{par_def} and the conditional
It\^o isometry, we obtain
\[
\begin{aligned}
\mathbb E_i[\epsilon_i R_i^\top]
&=\int_0^h
\mathbb E_i[\epsilon_iY_s^\top]A_0^\top\,ds+(C_0X_i+D_0u_i)
\int_0^h(\mathbb E_iY_s)^\top C_0^\top\,ds.
\end{aligned}
\]
By the conditional Cauchy--Schwarz inequality,
\[
\begin{aligned}
\|\mathbb E_i[\epsilon_i R_i^\top]\|_F
&\leq K\int_0^h
(\mathbb E_i\|\epsilon_i\|^2)^{1/2}
(\mathbb E_i\|Y_s\|^2)^{1/2}\,ds+K\|Z_i\|\int_0^h\|\mathbb E_iY_s\|\,ds\\
&\leq K(1+\|Z_i\|^2)
\int_0^h(\sqrt{hs}+s)\,ds\\
&\leq Kh^2(1+\|Z_i\|^2).
\end{aligned}
\]
Since $\mathbb E_i[\epsilon_i\epsilon_i^\top]
=\Lambda_i(\Psi_0)$, it follows from
\eqref{eq:drift_bounds} that
\begin{equation}\label{eq:Ni_mean}
\begin{aligned}
\|\mathbb E_iN_i\|_F
&=\frac1h\left\|\mathbb E_i\left[
\epsilon_iR_i^\top+R_i\epsilon_i^\top
+R_iR_i^\top\right]\right\|_F\\
&\leq\frac1h\left(
2\|\mathbb E_i[\epsilon_iR_i^\top]\|_F
+\mathbb E_i\|R_i\|^2\right)\leq Kh(1+\|Z_i\|^2).
\end{aligned}
\end{equation}

For $j\leq i$, since $Z_j$ is
$\mathcal F_{t_i}$-measurable, we have
\[
\begin{aligned}
\mathbb E\|\mathbb E_i[Z_jZ_j^\top\otimes N_i]\|_F
&=\mathbb E\left[
\|Z_j\|^2\|\mathbb E_iN_i\|_F\right]\leq Kh\,\mathbb E\left[
\|Z_j\|^2(1+\|Z_i\|^2)\right]\leq Kh,
\end{aligned}
\]
where the last inequality follows from
Assumption~\ref{ass:smoothness}. For $j>i$, notice that $N_i$ is measurable with respect to
$\mathcal F_{t_i}\vee\sigma(X_{i+1})$.
By the tower property and the definition of
$G_{ij}$,
\[
\mathbb E_i[Z_jZ_j^\top\otimes N_i]
=\mathbb E_i[G_{ij}(X_{i+1})\otimes N_i].
\]
By Assumption~\ref{assum:regularity} and Taylor's
formula, we have
\[
G_{ij}(X_{i+1})
=G_{ij}(X_i)
+\nabla G_{ij}(X_i)[\Delta X_i]+Q_{ij},
\]
where $\nabla G_{ij}(X_i)[\Delta X_i]$ denotes
the directional derivative of $G_{ij}$ at $X_i$
in the direction $\Delta X_i$, and the remainder
$Q_{ij}$ satisfies
\[
\begin{aligned}
\|Q_{ij}\|_F
&\leq\frac12\sup_{0\leq\theta\leq1}
\|\nabla^2G_{ij}(X_i+\theta\Delta X_i)\|
\|\Delta X_i\|^2\\
&\leq K(1+\|X_i\|+\|\Delta X_i\|)
\|\Delta X_i\|^2.
\end{aligned}
\]
By Assumption~\ref{ass:smoothness} and the
increment estimates in the proof of
Theorem~\ref{thm:drift_consistency}, we have
\[
\begin{aligned}
\mathbb E\|Q_{ij}\|_F^2
&\leq K\mathbb E\left[
(1+\|X_i\|^2)\|\Delta X_i\|^4
+\|\Delta X_i\|^6\right]\\
&\leq Kh^2\mathbb E\left[
(1+\|X_i\|^2)(1+\|Z_i\|^4)\right]+Kh^3\mathbb E(1+\|Z_i\|^6)\\
&\leq Kh^2.
\end{aligned}
\]
Similarly, by Assumption~\ref{assum:regularity},
\[
\begin{aligned}
\mathbb E\|\nabla G_{ij}(X_i)[\Delta X_i]\|_F^2
\leq K\mathbb E\left[
(1+\|X_i\|^2)\|\Delta X_i\|^2\right]\leq Kh.
\end{aligned}
\]
Moreover, by the definition of $G_{ij}$ and
conditional Jensen's inequality,
\[
\begin{aligned}
\mathbb E\|G_{ij}(X_{i+1})\|_F^2
\leq\mathbb E\|Z_jZ_j^\top\|_F^2=\mathbb E\|Z_j\|^4\leq K.
\end{aligned}
\]
It follows from the Taylor expansion that
\[
\begin{aligned}
\mathbb E\|G_{ij}(X_i)\|_F^2
\leq3\mathbb E\|G_{ij}(X_{i+1})\|_F^2+3\mathbb E\|\nabla G_{ij}(X_i)
[\Delta X_i]\|_F^2+3\mathbb E\|Q_{ij}\|_F^2\leq K.
\end{aligned}
\]

To estimate the linear term, define $N_i^0:=\frac1h\left(
\epsilon_i\epsilon_i^\top-\Lambda_i(\Psi_0)
\right).$ By \eqref{eq:drift_bounds} and the
Cauchy-Schwarz inequality,
\[
\begin{aligned}
\mathbb E\|N_i-N_i^0\|_F^2
&\leq\frac K{h^2}\mathbb E\left[
\|\epsilon_i\|^2\|R_i\|^2+\|R_i\|^4\right]\\
&\leq\frac{K}{h^2}\left[
(\mathbb E\|\epsilon_i\|^4)^{1/2}
(\mathbb E\|R_i\|^4)^{1/2}
+\mathbb E\|R_i\|^4
\right]\\
&\leq\frac K{h^2}(h^3+h^4)
\leq Kh.
\end{aligned}
\]
Since $\mathbb E\|N_i^0\|_F^2\leq K$, we also
have $\mathbb E\|N_i\|_F^2\leq K$.
Furthermore, the conditional symmetry of
$\Delta W_i$ implies that $\mathbb E_i[\epsilon_i\otimes N_i^0]=0$. 
Since $\nabla G_{ij}(X_i)$ is $\mathcal F_{t_i}$-measurable, it follows that
\[
\mathbb E_i[\nabla G_{ij}(X_i)[\epsilon_i]
\otimes N_i^0]=0.
\]
Consequently,
\[
\begin{aligned}
\mathbb E_i\big[
\nabla G_{ij}(X_i)[\Delta X_i]\otimes N_i\big]=\mathbb E_i\big[
\nabla G_{ij}(X_i)[\Delta X_i-\epsilon_i]
\otimes N_i\big]+\mathbb E_i\big[
\nabla G_{ij}(X_i)[\epsilon_i]\otimes(N_i-N_i^0)
\big].
\end{aligned}
\]
Since $\Delta X_i-\epsilon_i=h\Theta^\top Z_i+R_i$,
we have $\mathbb E\|\Delta X_i-\epsilon_i\|^4
\leq Kh^4$. By H\"older's inequality and
Assumption~\ref{assum:regularity},
\[
\begin{aligned}
&\mathbb E\left\|\mathbb E_i\big[
\nabla G_{ij}(X_i)[\Delta X_i]\otimes N_i\big]\right\|_F\\
\leq & K\mathbb E\big[(1+\|X_i\|)
\|\Delta X_i-\epsilon_i\|\|N_i\|_F\big]+K\mathbb E\big[(1+\|X_i\|)
\|\epsilon_i\|\|N_i-N_i^0\|_F\big]\\
\leq & K(h+\sqrt h\sqrt h)\leq Kh.
\end{aligned}
\]
Combining the above estimates with
\eqref{eq:Ni_mean}, we conclude that
\[
\begin{aligned}
&\mathbb E\|\mathbb E_i[
Z_jZ_j^\top\otimes N_i]\|_F\\
\leq  & \mathbb E\big[
\|G_{ij}(X_i)\|_F\|\mathbb E_iN_i\|_F\big]
+Kh+\mathbb E\big[\|Q_{ij}\|_F\|N_i\|_F\big]
\leq  Kh,
\end{aligned}
\]
where the last inequality follows from the
Cauchy--Schwarz inequality. This completes the proof.
\end{proof}

\begin{theorem}
\label{thm:diffusion_consistency}
Under Assumptions~\ref{ass:smoothness},
\ref{assu2}, \ref{assu3}, and~\ref{assum:regularity},
suppose that $\Psi_0\neq0$ and $m\geq1$ is fixed.
For $0<h_n\leq1$, the estimator in \eqref{mse2}
satisfies
\begin{equation}
\label{eq:diffusion_rate}
\min_{s\in\{-1,1\}}
\|\widehat\Psi_L-s\Psi_0\|_F
=O_p\left(\frac{1}{\sqrt L}+h_n\right).
\end{equation}
In particular, if $h_n\to0$ and $T_n\to\infty$
as $n\to\infty$, then
\[
\min_{s\in\{-1,1\}}
\|\widehat\Psi_L-s\Psi_0\|_F
\xrightarrow{p}0.
\]
\end{theorem}

\begin{proof}
\textit{Step 1: Error Decomposition.}
Let $\delta_n:=\widehat\Theta_n-\Theta$. By \eqref{eq:sampled_exact}, the estimated residual
satisfies
\[
\widehat\epsilon_k
=\epsilon_k^*-h_n\delta_n^\top Z_k,
\]
where $\epsilon_k^*$ is defined in
Lemma~\ref{lem:cross_term}.
Consequently,
\begin{equation}\label{eq:plug_in}
\begin{aligned}
\frac{\widehat{\mathcal V}_\ell
-\Psi_0^\top\mathcal M_\ell\Psi_0}{mh_n}=\frac1m\sum_{k\in\mathcal S_\ell}N_k-\sqrt{h_n}
(P_\ell^\top\delta_n+\delta_n^\top P_\ell)+\frac1m\delta_n^\top\mathcal M_\ell\delta_n,
\end{aligned}
\end{equation}
where $P_\ell:=\frac1m\sum_{k\in\mathcal S_\ell}
\frac{Z_k(\epsilon_k^*)^\top}{\sqrt{h_n}}$ and $N_k$ is defined in Lemma~\ref{lem:cross_term}. 

\textit{Step 2: Bounds on the Error Terms.}
In the following, we first show that
\begin{equation}\label{eq:diff_cross_rate}
\begin{aligned}
&\left\|\frac1L\sum_{\ell=1}^L
\frac{\mathcal M_\ell}{mh_n}\otimes
\frac{\widehat{\mathcal V}_\ell-
\mathcal V_\ell(\Psi_0)}{mh_n}\right\|_F=O_p\left(\frac1{\sqrt L}+h_n\right).
\end{aligned}
\end{equation}
Substituting \eqref{eq:plug_in} into the left-hand side of \eqref{eq:diff_cross_rate}, we consider the three resulting terms separately. For the first term, let
\[
\begin{aligned}
U_\ell
&:=\frac{\mathcal M_\ell}{mh_n}\otimes
\frac1m\sum_{i\in\mathcal S_\ell}N_i=\frac1{m^2}\sum_{i,j\in\mathcal S_\ell}
Z_jZ_j^\top\otimes N_i.
\end{aligned}
\]
Let $\mathbb E_\ell^*[\cdot]
:=\mathbb E[\cdot\mid\mathcal F_{t_{(\ell-1)m}}]$. By the tower property, Jensen's inequality,
and Lemma~\ref{lem:cross_term}, we have
\[
\begin{aligned}
\mathbb E\|\mathbb E_\ell^*U_\ell\|_F
&\leq\frac1{m^2}\sum_{i,j\in\mathcal S_\ell}
\mathbb E\|\mathbb E_i[
Z_jZ_j^\top\otimes N_i]\|_F\leq Kh_n.
\end{aligned}
\]
Moreover, by Assumption~\ref{ass:smoothness}
and \eqref{eq:drift_bounds}, we have
\[
\mathbb E\|\epsilon_i^*\|^8\leq Kh_n^4,
\;
\mathbb E\|N_i\|_F^4\leq K.
\]
By Jensen's and H\"older's inequalities,
$$
\begin{aligned}
\mathbb E\|U_\ell\|_F^2
\leq\frac1{m^2}\sum_{i,j\in\mathcal S_\ell}
\mathbb E[\|Z_j\|^4\|N_i\|_F^2]\leq\frac1{m^2}\sum_{i,j\in\mathcal S_\ell}
(\mathbb E\|Z_j\|^8)^{1/2}
(\mathbb E\|N_i\|_F^4)^{1/2}\leq K.
\end{aligned}
$$
Since $U_\ell-\mathbb E_\ell^*U_\ell$
are martingale differences, by orthogonality,
\[
\begin{aligned}
&\mathbb E\left\|
\frac1L\sum_{\ell=1}^L
(U_\ell-\mathbb E_\ell^*U_\ell)
\right\|_F^2=\frac1{L^2}\sum_{\ell=1}^L
\mathbb E\|U_\ell-\mathbb E_\ell^*U_\ell\|_F^2
\leq\frac KL.
\end{aligned}
\]
Consequently, by Markov's inequality,
\begin{equation}\label{eq:diff_noise_rate}
\frac1L\sum_{\ell=1}^L U_\ell
=O_p\left(\frac1{\sqrt L}+h_n\right).
\end{equation}
We next consider the remaining two terms in
\eqref{eq:plug_in}.
By Assumption~\ref{ass:smoothness},
\eqref{eq:drift_bounds}, and H\"older's inequality,
we have
\[
\mathbb E\left\|
\frac{\mathcal M_\ell}{mh_n}\right\|_F^2
\leq K,\;
\mathbb E\|P_\ell\|_F^2\leq K.
\]
Then, by the Cauchy--Schwarz inequality,
\[
\frac1L\sum_{\ell=1}^L
\left\|\frac{\mathcal M_\ell}{mh_n}\right\|_F
\|P_\ell\|_F=O_p(1),\;\frac1L\sum_{\ell=1}^L
\left\|\frac{\mathcal M_\ell}{mh_n}\right\|_F^2
=O_p(1).
\]
By Theorem~\ref{thm:drift_consistency}, we have
\[
\begin{aligned}
\sqrt{h_n}\|\delta_n\|_F
=O_p(n^{-1/2}+h_n^{3/2}),\;h_n\|\delta_n\|_F^2
=O_p(n^{-1}+h_n^3).
\end{aligned}
\]
Since $n=mL$ and $0<h_n\leq1$, combining
these bounds with \eqref{eq:plug_in} and
\eqref{eq:diff_noise_rate} establishes
\eqref{eq:diff_cross_rate}.

\textit{Step 3: Consistency of $\widehat\Psi_L$.}
For $\Psi=[\psi_1,\ldots,\psi_p]$, define
$\mathcal D(\Psi)\in\mathbb R^{(p+q)^2\times p^2}$ whose $(i+(j-1)p)$-th column is given by
$\frac12\operatorname{vec}
(\psi_i\psi_j^\top+\psi_j\psi_i^\top),
\; 1\leq i,j\leq p.$ Then
\[
\operatorname{vec}(\mathcal V_\ell(\Psi))
=\mathcal D(\Psi)^\top
\operatorname{vec}(\mathcal M_\ell).
\]
Let $\Delta\mathcal D:=
\mathcal D(\widehat\Psi_L)-\mathcal D(\Psi_0)$.
By the optimality of $\widehat\Psi_L$ in
\eqref{mse2}, we have
\[
\begin{aligned}
\sum_{\ell=1}^L
\|\widehat{\mathcal V}_\ell-
\mathcal V_\ell(\widehat\Psi_L)\|_F^2\leq\sum_{\ell=1}^L
\|\widehat{\mathcal V}_\ell-
\mathcal V_\ell(\Psi_0)\|_F^2.
\end{aligned}
\]
Expanding the squares and canceling the common terms,
we obtain
\[
\begin{aligned}
\sum_{\ell=1}^L
\|\mathcal V_\ell(\widehat\Psi_L)
-\mathcal V_\ell(\Psi_0)\|_F^2\leq 2\sum_{\ell=1}^L
\left\langle
\widehat{\mathcal V}_\ell-\mathcal V_\ell(\Psi_0),
\mathcal V_\ell(\widehat\Psi_L)-\mathcal V_\ell(\Psi_0)
\right\rangle_F.
\end{aligned}
\]
By the definition of $\Delta\mathcal D$,
\[
\begin{aligned}
\|\mathcal G_L\Delta\mathcal D\|_F^2
&\leq 2\left\langle\Delta\mathcal D,
\sum_{\ell=1}^L
\operatorname{vec}(\mathcal M_\ell)
\operatorname{vec}\big(
\widehat{\mathcal V}_\ell-\mathcal V_\ell(\Psi_0)
\big)^\top
\right\rangle_F.
\end{aligned}
\]

Applying the Cauchy-Schwarz inequality, we obtain
\begin{equation}\label{eq:diff_basic}
\begin{aligned}
\frac{1}{Lm^2h_n^2}
\|\mathcal G_L\Delta\mathcal D\|_F^2
\leq  2\|\Delta\mathcal D\|_F\times
\left\|\frac1L\sum_{\ell=1}^L
\frac{\mathcal M_\ell}{mh_n}\otimes
\frac{\widehat{\mathcal V}_\ell-
\mathcal V_\ell(\Psi_0)}{mh_n}\right\|_F,
\end{aligned}
\end{equation}
By the symmetry of $\mathcal M_\ell$ and
the rank condition in Assumption~\ref{assu3},
we have
\[
\operatorname{vec}(M)^\top\Sigma_{\mathcal M}
\operatorname{vec}(M)>0,\;\forall\,0\neq M\in\mathbb S^{p+q}.
\]
Since each column of $\Delta\mathcal D$ is the
vectorization of a symmetric matrix, there exists
a constant $c>0$ such that
\[
\mathbb P\left(
\frac{\|\mathcal G_L\Delta\mathcal D\|_F^2}
{Lm^2h_n^2}
\geq c\|\Delta\mathcal D\|_F^2
\right)\to1.
\]
Combining this inequality with
\eqref{eq:diff_cross_rate} and
\eqref{eq:diff_basic}, we obtain
\begin{equation}\label{eq:diff_quadratic_rate}
\|\Delta\mathcal D\|_F
=O_p\left(\frac1{\sqrt L}+h_n\right).
\end{equation}

Let $U:=\widehat\Psi_L-\Psi_0$ and
$V:=\widehat\Psi_L+\Psi_0$. By the definition of $\mathcal D$, through direct expansion
\[
\begin{aligned}
4\|\Delta\mathcal D\|_F^2
={}&\|U\|_F^2\|V\|_F^2
+\langle U,V\rangle_F^2+\|U^\top V\|_F^2+\|UV^\top\|_F^2\\
\geq{}&\|U\|_F^2\|V\|_F^2.
\end{aligned}
\]
Since $\max\{\|U\|_F,\|V\|_F\}
\geq \frac12\|U-V\|_F
=\|\Psi_0\|_F>0,$ 
it follows from \eqref{eq:diff_quadratic_rate} that
\[
\begin{aligned}
\min_{s\in\{-1,1\}}
\|\widehat\Psi_L-s\Psi_0\|_F
\leq \frac{2\|\Delta\mathcal D\|_F}
{\|\Psi_0\|_F}=O_p\left(\frac1{\sqrt L}+h_n\right).
\end{aligned}
\]
The consistency follows immediately from
$h_n\to0$ and $L=n/m\to\infty$.
\end{proof}

Let $\psi:=\operatorname{vec}(\Psi)$ and
$\psi_0:=\operatorname{vec}(\Psi_0)$.
For the $\ell$-th segment, define the normalized
loss function evaluated using the true drift
parameters as
\[
\widetilde q_\ell(\psi):=
\frac{1}{m^2h_n^2}
\left\|
\sum_{i\in\mathcal S_\ell}
\epsilon_i^*(\epsilon_i^*)^\top
-\mathcal V_\ell(\Psi)
\right\|_F^2,
\]
where $\epsilon_i^*$ is defined in
Lemma~\ref{lem:cross_term}. Similar to Assumption~\ref{ass:drift_cov} for drift
estimation, we impose the following Assumption~\ref{assu5} to establish the asymptotic normality of the diffusion parameter estimator.
\begin{assumption}
\label{assu5}
The average conditional covariance of the gradient
satisfies
\begin{equation}\label{eq:diff_cov}
\frac1L\sum_{\ell=1}^L
\operatorname{Cov}\left(
\nabla\widetilde q_\ell(\psi_0)
\mid\mathcal F_{t_{(\ell-1)m}}
\right)
\xrightarrow{p}\Omega_q,
\end{equation}
where $\Omega_q$ is a deterministic positive
semidefinite matrix.
\end{assumption}

Define $\widehat\psi_L:=
\operatorname{vec}(s_L\widehat\Psi_L)$, where $s_L\in\arg\min_{s\in\{-1,1\}}
\|s\widehat\Psi_L-\Psi_0\|_F.$ In case of a tie, take $s_L=1$.



\begin{theorem}
\label{thm:diffusion_normality}
Under the conditions of
Theorem~\ref{thm:diffusion_consistency}
and Assumption~\ref{assu5}, suppose that
$T_n\to\infty$ and $nh_n^2\to0$ as $n\to\infty$.
Then
\begin{equation}\label{Sigma_D}
\frac1L\sum_{\ell=1}^L
\nabla^2\widetilde q_\ell(\psi_0)
\xrightarrow{p}\Sigma_q\succ0,
\end{equation}
where $\Sigma_q$ is a deterministic matrix.
Moreover,
\[
\sqrt L\,(\widehat\psi_L-\psi_0)
\xrightarrow{d}
\mathcal N\!\left(0,
\Sigma_q^{-1}\Omega_q\Sigma_q^{-1}\right),
\]
where $\Omega_q$ is defined in
\eqref{eq:diff_cov}.
\end{theorem}

\begin{proof}
\textit{Step 1: Asymptotic Normality of the Gradient.}
By the definition of $\widetilde q_\ell$,
\[
\begin{aligned}
\nabla\widetilde q_\ell(\psi_0)
&=-\frac{4}{m^2h_n}
\operatorname{vec}\left(
\mathcal M_\ell\Psi_0
\sum_{i\in\mathcal S_\ell}N_i
\right)=-\frac{4}{m^2}
\sum_{i,j\in\mathcal S_\ell}
\operatorname{vec}
\left(Z_jZ_j^\top\Psi_0N_i\right).
\end{aligned}
\]
Let $\mathbb E_\ell^*[\cdot]:=
\mathbb E[\cdot\mid\mathcal F_{t_{(\ell-1)m}}]$.
By Lemma~\ref{lem:cross_term} and the tower
property, we have
\[
\mathbb E\left\|
\mathbb E_\ell^*
[\nabla\widetilde q_\ell(\psi_0)]
\right\|\leq Kh_n.
\]
Consequently, by Markov's inequality and
$nh_n^2\to0$,
\begin{equation}\label{eq:diff_score}
\begin{aligned}
&\frac1{\sqrt L}\sum_{\ell=1}^L
\mathbb E_\ell^*
[\nabla\widetilde q_\ell(\psi_0)]=O_p(\sqrt Lh_n)=o_p(1).
\end{aligned}
\end{equation}
Let $d_\ell:=\nabla\widetilde q_\ell(\psi_0)
-\mathbb E_\ell^*
[\nabla\widetilde q_\ell(\psi_0)].$ Then $\{d_\ell\}$ forms a martingale difference array. By Assumption~\ref{assu5},
\[
\frac1L\sum_{\ell=1}^L
\mathbb E_\ell^*[d_\ell d_\ell^\top]
\xrightarrow{p}\Omega_q.
\]
Moreover, by Assumption~\ref{ass:smoothness}
and \eqref{eq:drift_bounds}, we have $\mathbb E\|\epsilon_i^*\|^{12}\leq Kh_n^6,
\;
\mathbb E\|N_i\|_F^6\leq K.$ 
It follows from H\"older's and Jensen's
inequalities that
\[
\mathbb E\|\nabla\widetilde q_\ell(\psi_0)\|^3
\leq K,\quad
\mathbb E\|d_\ell\|^3\leq K.
\]
For any $\varepsilon>0$, we have
\[
\begin{aligned}
\mathbb E\left[
\frac1L\sum_{\ell=1}^L
\mathbb E_\ell^*\left[
\|d_\ell\|^2
\mathbf 1_{\{\|d_\ell\|>\varepsilon\sqrt L\}}
\right]\right]\leq\frac1{\varepsilon L^{3/2}}
\sum_{\ell=1}^L\mathbb E\|d_\ell\|^3
\leq\frac K{\varepsilon\sqrt L}\to0.
\end{aligned}
\]
Thus, the conditional Lindeberg condition
follows from Markov's inequality. By the martingale central limit theorem
\cite[Theorem~2.3]{Hausler2024}
and \eqref{eq:diff_score}, we obtain
\begin{equation}\label{eq:diff_score_clt}
\frac1{\sqrt L}\sum_{\ell=1}^L
\nabla\widetilde q_\ell(\psi_0)
\xrightarrow{d}\mathcal N(0,\Omega_q).
\end{equation}
\textit{Step 2: Effect of Drift Estimation.}
Let $q_\ell(\psi):=\frac{1}{m^2h_n^2}
\left\|\widehat{\mathcal V}_\ell-
\mathcal V_\ell(\Psi)\right\|_F^2.$ We first show that
\begin{equation}\label{eq:diff_drift_effect}
\frac1{\sqrt L}\sum_{\ell=1}^L
\left(\nabla q_\ell(\psi_0)
-\nabla\widetilde q_\ell(\psi_0)\right)
=o_p(1).
\end{equation}
Let $\delta_n$ and $P_\ell$ be defined as in
\eqref{eq:plug_in}. We first establish that
\begin{equation}\label{eq:diff_linear_bound}
\begin{aligned}
\left\|\frac1L\sum_{\ell=1}^L
\frac{\mathcal M_\ell}{mh_n}\otimes P_\ell
\right\|_F=O_p\left(\frac1{\sqrt L}+\sqrt{h_n}\right).
\end{aligned}
\end{equation}
By the definition of $P_\ell$, $\frac{\mathcal M_\ell}{mh_n}\otimes P_\ell
=\frac1{m^2}\sum_{i,j\in\mathcal S_\ell}
Z_jZ_j^\top\otimes
\frac{Z_i(\epsilon_i^*)^\top}{\sqrt{h_n}}.$ 

For $j\leq i$, since $Z_i$ and $Z_j$ are
$\mathcal F_{t_i}$-measurable and
$\mathbb E_i[\epsilon_i^*]=\mathbb E_i[R_i]$,
it follows from \eqref{eq:drift_bounds} that
\[
\mathbb E\left\|
\mathbb E_i\left[
Z_jZ_j^\top\otimes
\frac{Z_i(\epsilon_i^*)^\top}{\sqrt{h_n}}
\right]\right\|_F
\leq Kh_n^{3/2}.
\]
For $j>i$, by the tower property,
\[
\begin{aligned}
&\mathbb E_i\left[
Z_jZ_j^\top\otimes
\frac{Z_i(\epsilon_i^*)^\top}{\sqrt{h_n}}
\right]=\mathbb E_i\left[
G_{ij}(X_{i+1})\otimes
\frac{Z_i(\epsilon_i^*)^\top}{\sqrt{h_n}}
\right].
\end{aligned}
\]
By Assumption~\ref{assum:regularity} and
the increment estimates in the proof of
Theorem~\ref{thm:drift_consistency},
\[
\begin{aligned}
\mathbb E\|G_{ij}(X_{i+1})-G_{ij}(X_i)\|_F^2
\leq Kh_n,\;\mathbb E\|G_{ij}(X_i)\|_F^2\leq K.
\end{aligned}
\]
Thus, by the Cauchy-Schwarz inequality
and \eqref{eq:drift_bounds},
\[
\begin{aligned}
&\mathbb E\left\|
\mathbb E_i\left[
Z_jZ_j^\top\otimes
\frac{Z_i(\epsilon_i^*)^\top}{\sqrt{h_n}}
\right]\right\|_F\\
\leq&\frac1{\sqrt{h_n}}
\mathbb E\left[
\|G_{ij}(X_i)\|_F\|Z_i\|
\|\mathbb E_iR_i\|\right]+\frac1{\sqrt{h_n}}
\mathbb E\left[
\|G_{ij}(X_{i+1})-G_{ij}(X_i)\|_F
\|Z_i\|\|\epsilon_i^*\|\right]\\
\leq & K(h_n^{3/2}+\sqrt{h_n})
\leq K\sqrt{h_n}.
\end{aligned}
\]
Combining the above two cases, we obtain $\mathbb E\left\|
\mathbb E_\ell^*\left[
\frac{\mathcal M_\ell}{mh_n}\otimes P_\ell
\right]\right\|_F
\leq K\sqrt{h_n}.$ 
Moreover, by Assumption~\ref{ass:smoothness}
and \eqref{eq:drift_bounds}, $\mathbb E\left\|
\frac{\mathcal M_\ell}{mh_n}\otimes P_\ell
\right\|_F^2\leq K.$ Following the same argument as in Step~2 of
the proof of Theorem~\ref{thm:diffusion_consistency},
we obtain \eqref{eq:diff_linear_bound}. By Theorem~\ref{thm:drift_consistency}
and $nh_n^2\to0$, we have
$\|\delta_n\|_F=O_p(T_n^{-1/2})$.
It follows from \eqref{eq:plug_in} and
\eqref{eq:diff_linear_bound} that
\[
\begin{aligned}
&\left\|\frac1{\sqrt L}\sum_{\ell=1}^L
\left(\nabla q_\ell(\psi_0)
-\nabla\widetilde q_\ell(\psi_0)\right)
\right\| \\
 \leq &  K\sqrt{Lh_n}\|\delta_n\|_F
\left\|\frac1L\sum_{\ell=1}^L
\frac{\mathcal M_\ell}{mh_n}\otimes P_\ell
\right\|_F+K\sqrt Lh_n\|\delta_n\|_F^2
\frac1L\sum_{\ell=1}^L
\left\|\frac{\mathcal M_\ell}{mh_n}\right\|_F^2\\
= &O_p\left(
\frac{L^{-1/2}+\sqrt{h_n}}{\sqrt m}
+\frac1{m\sqrt L}\right)
=o_p(1),
\end{aligned}
\]
which establishes \eqref{eq:diff_drift_effect}.
Combining \eqref{eq:diff_score_clt} and
\eqref{eq:diff_drift_effect}, we obtain
\begin{equation}\label{eq:feasible_score_clt}
\frac1{\sqrt L}\sum_{\ell=1}^L
\nabla q_\ell(\psi_0)
\xrightarrow{d}\mathcal N(0,\Omega_q).
\end{equation}
\textit{Step 3: Asymptotic Normality of
$\widehat\psi_L$.}
Let $J_\ell$ denote the Jacobian of
$\operatorname{vec}(\mathcal V_\ell(\Psi))/(mh_n)$
with respect to $\psi$ at $\psi_0$.
For any $U\in\mathbb R^{(p+q)\times p}$,
$
J_\ell\operatorname{vec}(U)
=\frac1{mh_n}\operatorname{vec}\big(
U^\top\mathcal M_\ell\Psi_0+\Psi_0^\top\mathcal M_\ell U\big).$ 
Since each entry of $J_\ell$ is a linear
combination of the entries of
$\mathcal M_\ell/(mh_n)$, it follows from
Assumption~\ref{assu3} that $\frac2L\sum_{\ell=1}^L
J_\ell^\top J_\ell
\xrightarrow{p}\Sigma_q,$ 
where $\Sigma_q$ is a deterministic
positive semidefinite matrix. By direct differentiation and
\eqref{eq:diff_cross_rate}, we have
\[
\begin{aligned}
\left\|\frac1L\sum_{\ell=1}^L
\left(\nabla^2 q_\ell(\psi_0)
-2J_\ell^\top J_\ell\right)\right\|_F
& \leq  K\left\|\frac1L\sum_{\ell=1}^L
\frac{\mathcal M_\ell}{mh_n}\otimes
\frac{\widehat{\mathcal V}_\ell-
\mathcal V_\ell(\Psi_0)}{mh_n}\right\|_F\\
& = O_p(L^{-1/2}+h_n)=o_p(1).
\end{aligned}
\]
Similarly, by \eqref{eq:diff_noise_rate}, $\frac1L\sum_{\ell=1}^L
\left(\nabla^2\widetilde q_\ell(\psi_0)
-2J_\ell^\top J_\ell\right)=o_p(1).$ Consequently,
\[
\begin{aligned}
\frac1L\sum_{\ell=1}^L\nabla^2q_\ell(\psi_0)
\xrightarrow{p}\Sigma_q,\;
\frac1L\sum_{\ell=1}^L\nabla^2\widetilde q_\ell(\psi_0)
\xrightarrow{p}\Sigma_q.
\end{aligned}
\]
We next show that $\Sigma_q\succ0$.
Suppose that for some
$U\in\mathbb R^{(p+q)\times p}$,
$\operatorname{vec}(U)^\top\Sigma_q
\operatorname{vec}(U)=0.$ 
Then
$\frac1L\sum_{\ell=1}^L
\|J_\ell\operatorname{vec}(U)\|^2
\xrightarrow{p}0.$ By the definition of $J_\ell$, we have
\[
\frac1L\sum_{\ell=1}^L
\left\|
U^\top\frac{\mathcal M_\ell}{mh_n}\Psi_0
+\Psi_0^\top\frac{\mathcal M_\ell}{mh_n}U
\right\|_F^2\xrightarrow{p}0.
\]
As shown in the proof of
Theorem~\ref{thm:diffusion_consistency},
Assumption~\ref{assu3} ensures that $\operatorname{vec}(M)^\top\Sigma_{\mathcal M}
\operatorname{vec}(M)>0,
\;\forall\,0\neq M\in\mathbb S^{p+q}.$ Since each entry of $U^\top M\Psi_0+\Psi_0^\top MU$ is linear in $M$, the above convergence implies that
\[
U^\top M\Psi_0+\Psi_0^\top MU=0,
\;\forall M\in\mathbb S^{p+q}.
\]
In particular, taking $M=zz^\top$, $U^\top zz^\top\Psi_0+\Psi_0^\top zz^\top U=0,\;\forall z\in\mathbb R^{p+q}.$ 
Taking the squared Frobenius norm of both sides,
\[
\begin{aligned}
&2\|U^\top z\|^2\|\Psi_0^\top z\|^2
+2(z^\top U\Psi_0^\top z)^2=0.
\end{aligned}
\]
For any $z$ such that $\Psi_0^\top z\neq0$,
we have $U^\top z=0$.
Since $\Psi_0\neq0$, there exists $z_0$ such that
$\Psi_0^\top z_0\neq0$.
For any $z$ satisfying $\Psi_0^\top z=0$,
we have $\Psi_0^\top(z+z_0)\neq0$, and then, $U^\top z=U^\top(z+z_0)-U^\top z_0=0.$ 
Therefore, $U^\top z=0$ for all $z\in\mathbb R^{p+q}$,
which implies that $U=0$. Thus, $\Sigma_q\succ0$, which establishes
\eqref{Sigma_D}.

Let $Q_L(\psi):=L^{-1}\sum_{\ell=1}^Lq_\ell(\psi)$.
Since $Q_L(\psi)=Q_L(-\psi)$, it follows
from \eqref{equ2} that
$\nabla Q_L(\widehat\psi_L)=0$.
Expanding $\nabla Q_L(\widehat\psi_L)$ around
$\psi_0$ by Taylor's formula, we obtain
\[
0=\nabla Q_L(\psi_0)
+\nabla^2Q_L(\psi_0)(\widehat\psi_L-\psi_0)
+R_L,
\]
where $\|R_L\|\leq\frac12
\sup_{0\leq t\leq1}
\|\nabla^3Q_L(\psi_0+t(\widehat\psi_L-\psi_0))\|
\|\widehat\psi_L-\psi_0\|^2.$ Since $q_\ell(\psi)$ is a quartic polynomial in
$\psi$, we have $\|\nabla^3Q_L(\psi)\|
\leq\frac{K\|\psi\|}{L}
\sum_{\ell=1}^L
\left\|\frac{\mathcal M_\ell}{mh_n}\right\|_F^2.$ By Theorem~\ref{thm:diffusion_consistency}
and $nh_n^2\to0$, we have $\|\widehat\psi_L-\psi_0\|
=O_p(L^{-1/2}+h_n)=O_p(L^{-1/2}).$ 
Consequently,
\[
\begin{aligned}
&\sup_{0\leq t\leq1}
\|\nabla^3Q_L(\psi_0+t(\widehat\psi_L-\psi_0))\|\leq K(\|\psi_0\|+\|\widehat\psi_L-\psi_0\|)
\frac1L\sum_{\ell=1}^L
\left\|\frac{\mathcal M_\ell}{mh_n}\right\|_F^2
=O_p(1),
\end{aligned}
\]
and $\sqrt L\|R_L\|=\sqrt L\,O_p(L^{-1})
=o_p(1).$ Since $\nabla^2Q_L(\psi_0)\xrightarrow{p}
\Sigma_q\succ0$, we obtain
\[
\begin{aligned}
\sqrt L(\widehat\psi_L-\psi_0)
&=-[\nabla^2Q_L(\psi_0)]^{-1}
\sqrt L\nabla Q_L(\psi_0)+o_p(1)\\
&\xrightarrow{d}
\mathcal N(0,\Sigma_q^{-1}\Omega_q\Sigma_q^{-1}),
\end{aligned}
\]
where the convergence follows from
\eqref{eq:feasible_score_clt} and Slutsky's theorem.
\end{proof}

\subsection{Effects of Sampling Interval and Segment Length}
\label{subsec:sampling_segment}

In this subsection, we investigate the effects of
the sampling interval $h_n$ and the segment length
$m$ on the estimation accuracy based on the
theoretical results established above.

\textit{1) Effect of the sampling interval $h_n$.}
Table~\ref{tab:sampling} summarizes the sampling conditions and convergence rates for both estimators. The stochastic error bounds for drift and diffusion estimation are of orders $T_n^{-1/2}$ and $L^{-1/2}$,
respectively, while the discretization bias is of order $O(h_n)$ for both estimators.
\begin{table}[H]
\centering
\caption{Sampling conditions and convergence rates for drift and diffusion estimation.}
\label{tab:sampling}
\small
\setlength{\tabcolsep}{2pt}
\renewcommand{\arraystretch}{1.2}
\begin{tabular*}{0.7\columnwidth}
{@{\extracolsep{\fill}}lcc@{}}
\hline
 & Drift & Diffusion \\
\hline
Estimation error
& $O_p(T_n^{-1/2}+h_n)$
& $O_p(L^{-1/2}+h_n)$ \\
Consistency
& $h_n\to0,\ T_n\to\infty$
& $h_n\to0,\ T_n\to\infty$ \\
Asymptotic normality
& $T_n\to\infty,nh_n^3\to0$
& $T_n\to\infty,nh_n^2\to0$ \\
\hline
\end{tabular*}
\end{table}

For a fixed observation horizon $T_n$, decreasing
the sampling interval $h_n$ increases the number of sampling intervals $n=T_n/h_n$ and reduces the
discretization bias for both estimators.
For drift estimation, the stochastic error bound
$T_n^{-1/2}$ remains unchanged.
For diffusion estimation, however, the number
of segments $L=T_n/(mh_n)$ increases, and the
stochastic error bound decreases as $L^{-1/2}=\sqrt{\frac{mh_n}{T_n}}.$ Thus, increasing the sampling frequency alone does not reduce the stochastic error bound for drift estimation. A longer observation horizon is needed to reduce this term.

When the sample size $n$ is fixed, decreasing
$h_n$ shortens the observation horizon
$T_n=nh_n$. A smaller sampling interval reduces
the discretization bias but increases the
stochastic error bound for drift estimation.
Balancing $(nh_n)^{-1/2}$ and $h_n$, we have
\[
h_n\asymp n^{-1/3},\;
\|\widehat\Theta_n-\Theta\|_F=O_p(n^{-1/3}).
\]
For diffusion estimation, since $L=n/m$ remains
unchanged, decreasing $h_n$ reduces the
discretization bias without affecting the
stochastic error bound $L^{-1/2}$.

The choice $h_n\asymp n^{-1/3}$ satisfies the
sampling conditions for consistency of both
estimators. However, Theorems~\ref{thm:drift_normality}
and~\ref{thm:diffusion_normality} require a smaller sampling interval for asymptotic normality, namely, $\sqrt{T_n}h_n=\sqrt{nh_n^3}\to0,\;
\sqrt Lh_n=\sqrt{nh_n^2/m}\to0.$ For example, choosing $h_n=n^{-1/2}/\log n$ satisfies both conditions and ensures that $T_n\to\infty$. In this case,
\[
\begin{aligned}
\|\widehat\Theta_n-\Theta\|_F
=O_p(n^{-1/4}\sqrt{\log n}),\;\min_{s\in\{-1,1\}}
\|\widehat\Psi_L-s\Psi_0\|_F
=O_p(n^{-1/2}).
\end{aligned}
\]


\textit{2) Effect of the segment length.}
We next investigate the effect of the segment
length $m$ on the estimation accuracy of the
diffusion parameters. For a given trajectory
of $n$ sampling intervals, increasing $m$
reduces the number of segments $L=n/m$.
Averaging over more sampling intervals can
reduce the random fluctuations of the normalized
empirical covariance, but may also reduce the
sensitivity of the normalized theoretical
covariance to changes in the diffusion parameters, as illustrated in the following example.

Recall that $N_k^0$ and $J_\ell$ are defined
in the proofs of Lemma~\ref{lem:cross_term}
and Theorem~\ref{thm:diffusion_normality},
respectively. For each sampling interval, let $\mathcal J_k:=\left.
\frac{\partial\operatorname{vec}
(\Psi^\top Z_kZ_k^\top\Psi)}
{\partial\psi^\top}
\right|_{\psi=\psi_0}.$ Since $\mathcal M_\ell
=h_n\sum_{k\in\mathcal S_\ell}Z_kZ_k^\top$,
we have $J_\ell=\frac1m\sum_{k\in\mathcal S_\ell}
\mathcal J_k.$ Similarly, define $\bar N_{\ell,m}^0:=
\frac1m\sum_{k\in\mathcal S_\ell}N_k^0.$

\begin{proposition}
\label{prop:segment_effect}
Under Assumption~\ref{ass:smoothness}, for each
$\ell=1,\ldots,L$, we have
\begin{equation}
\label{eq:segment_noise}
\mathbb E\|\bar N_{\ell,m}^0\|_F^2
=\frac1{m^2}\sum_{k\in\mathcal S_\ell}
\mathbb E\|N_k^0\|_F^2
\leq\frac Km,
\end{equation}
where $K>0$ is independent of $n$, $m$, and $\ell$.
Moreover,
\begin{equation}
\label{eq:segment_jacobian}
\begin{aligned}
&\frac1m\sum_{k\in\mathcal S_\ell}
\mathcal J_k^\top\mathcal J_k-J_\ell^\top J_\ell=\frac1m\sum_{k\in\mathcal S_\ell}
(\mathcal J_k-J_\ell)^\top
(\mathcal J_k-J_\ell)\succeq0,
\end{aligned}
\end{equation}
where the equality holds if and only if $\mathcal J_k=J_\ell$ for all
$k\in\mathcal S_\ell$.
\end{proposition}
\begin{proof}
Since $\mathbb E_k[N_k^0]=0$ and $N_i^0$
is $\mathcal F_{t_j}$-measurable for $i<j$,
we have
\[
\mathbb E\langle N_i^0,N_j^0\rangle_F
=\mathbb E\langle N_i^0,\mathbb E_j[N_j^0]\rangle_F
=0.
\]
By the definition of $N_k^0$, we obtain
\[
\begin{aligned}
\mathbb E\|N_k^0\|_F^2
&=\mathbb E\left[
\|C_0X_k+D_0u_k\|^4
\mathbb E_k\left(
\frac{(\Delta W_k)^2}{h_n}-1
\right)^2\right]=2\mathbb E\|C_0X_k+D_0u_k\|^4\\
&\leq K\mathbb E\|Z_k\|^4\leq K,
\end{aligned}
\]
where the last inequality follows from
Assumption~\ref{ass:smoothness}.
Consequently,
\[
\begin{aligned}
\mathbb E\|\bar N_{\ell,m}^0\|_F^2
&=\frac1{m^2}\sum_{i,j\in\mathcal S_\ell}
\mathbb E\langle N_i^0,N_j^0\rangle_F=\frac1{m^2}\sum_{k\in\mathcal S_\ell}
\mathbb E\|N_k^0\|_F^2
\leq\frac Km.
\end{aligned}
\]
Since $\sum_{k\in\mathcal S_\ell}\mathcal J_k=mJ_\ell$,
we have
\[
\begin{aligned}
&\frac1m\sum_{k\in\mathcal S_\ell}
(\mathcal J_k-J_\ell)^\top(\mathcal J_k-J_\ell)=\frac1m\sum_{k\in\mathcal S_\ell}
\big(\mathcal J_k^\top\mathcal J_k
-\mathcal J_k^\top J_\ell
-J_\ell^\top\mathcal J_k
+J_\ell^\top J_\ell\big)\\
=&\frac1m\sum_{k\in\mathcal S_\ell}
\mathcal J_k^\top\mathcal J_k-J_\ell^\top J_\ell
\succeq0.
\end{aligned}
\]
Since each summand on the left-hand side is
positive semidefinite, the sum vanishes if and
only if $\mathcal J_k=J_\ell$ for all
$k\in\mathcal S_\ell$.
\end{proof}

\begin{example}
Consider the scalar system $dx(t)=u(t)\,dW(t)$
with $x(0)=1$ and $h_n=1$.
Suppose that a single trajectory
$(X_0,\ldots,X_4)=(1,2,1,2,0)$ is observed
under the control inputs $(u_0,\ldots,u_3)
=(-2,1,2,-1)$.
By \eqref{solu1}, we obtain
$(\widehat A_n,\widehat B_n)=(-0.4,0.1)$
and the corresponding residuals
$(\widehat\epsilon_0,\ldots,\widehat\epsilon_3)
=(1.6,-0.3,1.2,-1.1)$. When $m=1$, minimizing \eqref{mse2}, we have
\[
\begin{aligned}
(C-2D)^2=2.56,\;(2C+D)^2=0.09,\;(C+2D)^2=1.44,\;(2C-D)^2=1.21.
\end{aligned}
\]
Thus, $(\widehat C_L,\widehat D_L)=\pm(0.2,-0.7)$.
When $m=2$, the same trajectory is divided into
two segments, and the corresponding covariance
relations become
\[
\begin{aligned}
(C-2D)^2+(2C+D)^2=2.65,\;(C+2D)^2+(2C-D)^2=2.65.
\end{aligned}
\]
Both equations reduce to $C^2+D^2=0.53$.
Thus, infinitely many parameter pairs minimize
\eqref{mse2}. On the other hand, since
$N_k^0=u_k^2((\Delta W_k)^2-1)$, we have
$\operatorname{Var}(N_k^0)=2u_k^4$. For $m=1$, the average variance over the four segments is $(32+2+32+2)/4=17$. For $m=2$, by the independence of Brownian increments, the variance of the averaged
covariance error in each segment is $(32+2)/4=8.5$.
Thus, increasing $m$ from $1$ to $2$ reduces the average variance of the leading covariance error by half but results in a loss of identifiability.
\end{example}

To compare the estimation accuracy for different
segment lengths, we use the same normalization
$\sqrt{n}$. Since $n=mL$, it follows from Theorem~\ref{thm:diffusion_normality} that
\[
\sqrt n(\widehat\psi_L-\psi_0)
\xrightarrow{d}\mathcal N(0,V_m),
\;
V_m=m\Sigma_q(m)^{-1}\Omega_q(m)\Sigma_q(m)^{-1}.
\]
Among the segment lengths satisfying the conditions
of Theorem~\ref{thm:diffusion_normality}, we may
select the one that minimizes the total asymptotic
variance $\operatorname{tr}(V_m)$ of the diffusion
parameter estimator. We illustrate this selection
criterion through numerical examples in Section~5.


\section{Numerical Experiments}
\label{sec:numerical}
\begingroup
\raggedbottom\lefthyphenmin=3\righthyphenmin=3\emergencystretch=1em

We present three numerical experiments. The first examines the convergence of the proposed
estimators and the effect of segment length on
estimation accuracy. The second compares TS-LS with two other estimators on data from systems with feedback control. The third uses the estimated system matrices of the motor to design an optimal controller.

Each data set contains $n+1$ state observations from a single trajectory and the $n$ corresponding control inputs. The input is updated at each sampling time and held constant until the next observation. The sampling interval is $h=h_n$, and the observation horizon is $T=nh$. The $n$ increments form $L=n/m$ segments of $m$ increments each. We perform 1000 independent runs for each setting. Each run estimates all four matrices. For the diffusion errors, we apply the same sign $s_L$ from Theorem~\ref{thm:diffusion_normality} to $\widehat C_L$ and $\widehat D_L$. The total diffusion mean squared error (MSE) is the sum of the mean squared Frobenius errors for $C$ and $D$. We use the percentile bootstrap to compute 95\% confidence
intervals (CIs) in Fig.~\ref{fig:convergence_rates} and
Tables~\ref{tab:bias_mse_comparison} and~\ref{tab:motor_feedback}.
In Figs.~\ref{fig:segment_choice},
and~\ref{fig:vector_segments}, the CIs are based on
Monte Carlo standard errors.

\subsection{Experiment 1: Convergence and sensitivity analysis}
\label{subsec:exp1}

Consider the scalar system
\[
 dx(t)=[-2x(t)+u(t)]\,dt+[-0.4x(t)+0.2u(t)]\,dW(t),
\]
with $X_0\sim\mathcal N(0,0.12^2)$. The inputs \(u_k\) are i.i.d. uniformly distributed on \([-\sqrt3,\sqrt3]\) and independent of \(X_0\) and \(W\). We set $m=4$ and take
$T\in\{20,30,40,50\}$ with $h=T^{-2}$,
so that $L=T^3/4$ and $nh^2=1/T$.

To check Assumption~\ref{assu3}, we compute the limit of the normalized Gram matrix. By construction, $u_k$ is independent of $X_k$, with $\mathbb E[u_k]=0$ and $\mathbb E[u_k^2]=1$. Applying It\^o's formula to $x(t)^2$ and $x(t)^4$ and taking time averages over $[0,T]$, we obtain, as $T\to\infty$ and $h\to0$,
\[
 \frac1n\sum_{k=0}^{n-1} X_k^r\xrightarrow{p}\mu_r,\;r=2,4,\;
 \mu_2=\frac{D_0^2}{4-C_0^2}>0,\;
 \mu_4=\frac{3D_0^2\mu_2}{4-3C_0^2}.
\]
As $h\to0$, replacing the four states in each segment by the first changes the matrix by $o_p(1)$. Since the four inputs are independent with $\mathbb E[u_k^4]=9/5$, we obtain
\[
 \frac{\mathcal G_L^\top\mathcal G_L}{16Lh^2}
 \xrightarrow{p}
 \begin{pmatrix}
 \mu_4&0&0&\mu_2\\
 0&\mu_2/4&\mu_2/4&0\\
 0&\mu_2/4&\mu_2/4&0\\
 \mu_2&0&0&6/5
 \end{pmatrix}.
\]
Since $\mu_2>0$ and $6\mu_4/5>\mu_2^2$, the limit has the required rank of three. For Assumption~\ref{assum:regularity}, $u_{i+1}$ is independent of $\mathcal F_{t_i}$ and $X_{i+1}$. Thus, $G_{i,i+1}(y)=\operatorname{diag}(y^2,1)$. At each step, $\mathbb E[X_{k+1}^2\mid X_k=y]=e^{(2A_0+C_0^2)h}y^2+b_h$, where $b_h$ is independent of $y$. Iterating this identity for $i<j$ in the same segment gives $\|G'_{ij}(y)\|_F+\|G''_{ij}(y)\|_F
 =2e^{(2A_0+C_0^2)(j-i-1)h}(1+|y|)\le 2(1+|y|).$ 
Since $2A_0+C_0^2<0$, we can take $c=2$.

In Figure~\ref{fig:convergence_rates}, we show the root mean squared error (RMSE) for each parameter. The RMSEs for $A$ and $B$ follow the reference rate $T^{-1/2}$. For $C$ and $D$, the curves follow $L^{-1/2}=2T^{-3/2}$.
\begin{figure}[H]
\centering
\includegraphics[width=\linewidth]{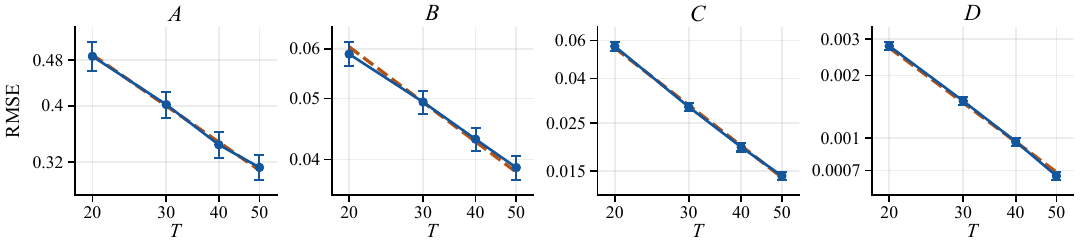}
\caption{RMSE versus $T$ on logarithmic scales. Dashed lines show the reference rates $T^{-1/2}$ for $A,B$ and $T^{-3/2}$ for $C,D$. Bars show 95\% bootstrap CIs for the RMSE.}
\label{fig:convergence_rates}
\end{figure}



Figure~\ref{fig:qq} examines the normal approximation at $T=50$ using the same runs as Fig.~\ref{fig:convergence_rates}. We scale the drift errors by $\sqrt T$ and the diffusion errors by $\sqrt L$, then divide each by its asymptotic standard deviation from Theorems~\ref{thm:drift_normality} and~\ref{thm:diffusion_normality}. Most quantiles for $B$ and $C$ lie within the normal reference band. Those for $A$ and $D$ generally fall below it. The deviation is most pronounced in the lower tail for $A$ and the upper tail for $D$.

\begin{figure}[H]
\centering
\includegraphics[width=\linewidth]{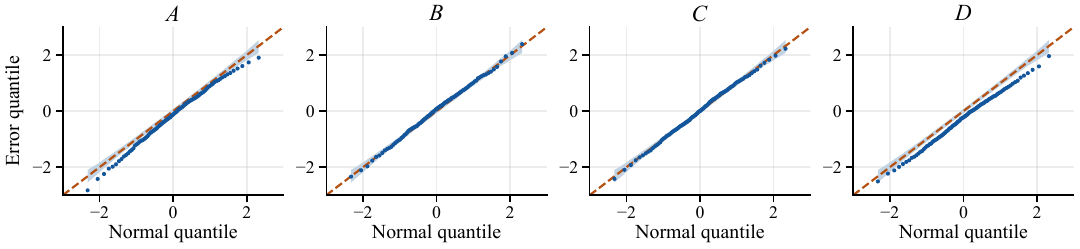}
\caption{Q--Q plots of the standardized errors at $T=50$. The dashed line is the diagonal. Shading shows the pointwise 95\% reference band under normality.}
\label{fig:qq}
\end{figure}

We next investigate the effect of the segment length \(m\) on the estimation accuracy of the diffusion parameters. With $T=4000$ and $h=0.002$, we apply TS-LS to the same trajectory with $m\in\{1,2,4,8,16,32\}$ and compare $n$ times the total diffusion MSE with the theoretical value $\operatorname{tr}(V_m)$ in Section~\ref{subsec:sampling_segment}. We first consider the scalar system
\[
 dx(t)=-a x(t)\,dt+u(t)\,dW(t),\quad X_0\sim\mathcal N(0,1/(2a)),
\]
with the same uniform input distribution. The diagonal entries of $V_m$ are
\[
 (V_m)_{11}=\frac{9a(7m+8)}{35},\quad
 (V_m)_{22}=\frac{9(35m^2+108m+32)}{14(5m+4)^2}.
\]
As $m$ increases, $(V_m)_{11}$ increases linearly at a rate of $9a/5$, whereas $(V_m)_{22}$ decreases and is independent of $a$. Thus, a smaller $a$ favors a larger segment length. As shown in Fig.~\ref{fig:segment_choice}, both $\operatorname{tr}(V_m)$ and the empirical MSE attain their minima among the candidate segment lengths at $m=4,8$, and $16$ for $a=0.016,0.008$, and $0.003$, respectively.

\begin{figure}[H]
\centering
\includegraphics[width=0.9\linewidth]{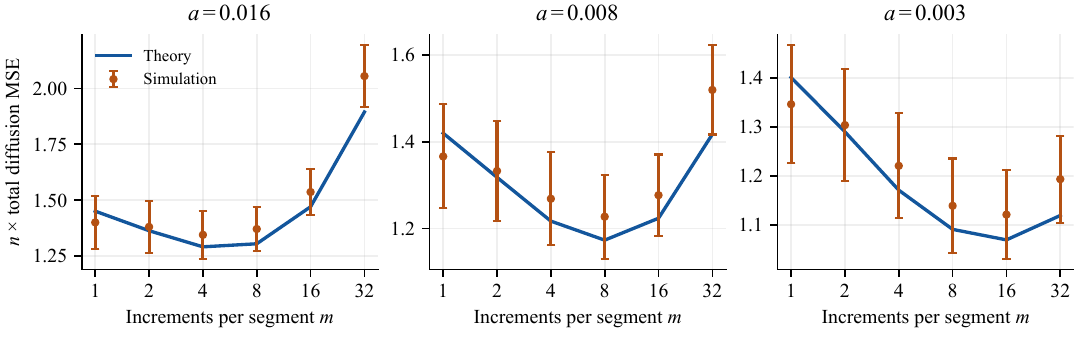}
\caption{Scalar system. Lines show $\operatorname{tr}(V_m)$ and points show $n$ times the total diffusion MSE. Bars show approximate 95\% CIs ($\pm1.96$ Monte Carlo standard errors).}
\label{fig:segment_choice}
\end{figure}

We next \textcolor{black}{consider} the two-dimensional system~\eqref{stoch_system} with
\[
\begin{aligned}
 A_0=0.04\begin{bmatrix}-1&-2\\2&-1\end{bmatrix},
 B_0=\begin{bmatrix}0.5\\-0.2\end{bmatrix},
 C_0=0.01\begin{bmatrix}1&-1\\1&1\end{bmatrix},
 D_0=d\begin{bmatrix}1\\0.5\end{bmatrix}.
\end{aligned}
\]
Here $X_0\sim\mathcal N(0,I_2)$. \textcolor{black}{The} inputs $u_k$ are i.i.d. standard normal and independent of $X_0$ and $W$. We vary $d\in\{1.1,2,4\}$ to change the strength of the input noise. We use the stationary moments up to order eight to compute $V_m$ as in Section~\ref{subsec:sampling_segment}. Figure~\ref{fig:vector_segments} shows that \textcolor{black}{stronger input noise favors longer segments}. For $d=1.1,2,4$, the theoretical and empirical minima on the grid \textcolor{black}{occur} at $m=4,8,16$, respectively. Relative to $m=1$, the total MSE \textcolor{black}{falls} by $17\%$, $39\%$, \textcolor{black}{and $57\%$}.

\begin{figure}[htbp]
\centering
\includegraphics[width=\linewidth]{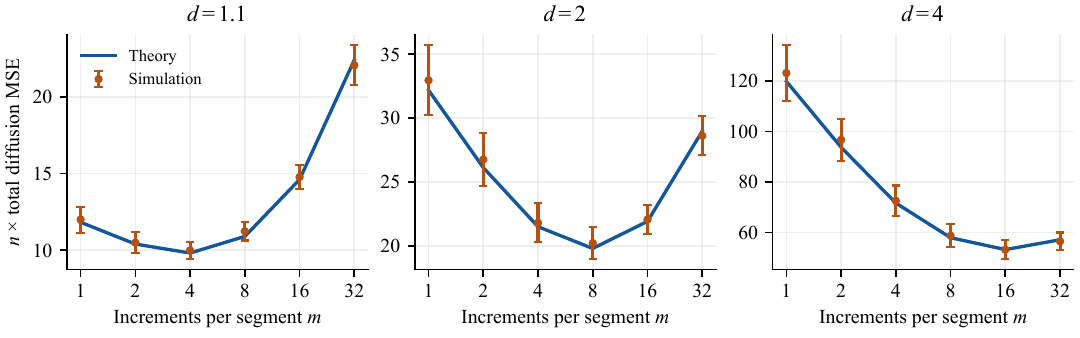}
\caption{Two-dimensional system. Lines show $\operatorname{tr}(V_m)$ and points show $n$ times the total diffusion MSE. Bars show approximate 95\% CIs ($\pm1.96$ Monte Carlo standard errors).}
\label{fig:vector_segments}
\end{figure}

\subsection{Experiment 2: Comparison with existing methods}
\label{subsec:exp2}
\setlength{\intextsep}{7pt plus 2pt minus 2pt}

\leavevmode We compare TS-LS with two estimators adapted to the identification problem considered in this paper, namely, a weighted generalized method of moments (GMM) estimator based on \cite{Hansen1982} and
a regression estimator based on the Kramers-Moyal
(KM) formulas \cite{Boninsegna2018}. \textcolor{black}{In both systems, the controller combines feedback from the current state with an exploration signal $e_k$ at each sampling time}. We set $T=60$ and $h=0.02$. \textcolor{black}{The} scalar system \textcolor{black}{is}
\[
 dx(t)=[-x(t)+0.5u(t)]\,dt+[-0.3x(t)+0.12u(t)]\,dW(t),
\]
with $X_0\sim\mathcal N(0,0.12^2)$ and $u_k=-0.1X_k+e_k$. The motor model is
\[
 d\theta=\omega\,dt,\;
 d\omega=(-\omega+0.5u)\,dt+(-0.3\omega+0.12u)\,dW,
\]
where $X_k=(\theta_k,\omega_k)^\top$ contains the angular position and velocity. We set $X_0\sim\mathcal N(0,0.12^2 I_2)$ and $u_k=-[0.1,\ 0.1]X_k+e_k$. In both systems, $e_k=b_k+0.1v_k$. Every 75 steps, $b_k$ switches between zero and a random level. We draw each new level and each $v_k$ independently from $\operatorname{Unif}[-1,1]$. Either phase is equally likely at the start of a run. Observations begin at the first step of that phase (\textit{Start at a switch}) or at a uniformly chosen step within it (\textit{Random start}). 

All three methods use the same trajectory and the same least squares estimates of $A$ and $B$ from Section~\ref{subsubsec:drift_estimation}. They differ in how they estimate $C$ and $D$ from the resulting residuals. For weighted GMM, we use the distinct entries of
$Z_kZ_k^\top$ as instruments and estimate the
weighting matrix using the variance residuals
from the TS-LS fit with $m=1$ for the scalar
state or the motor velocity.
For KM regression, we regress
$\widehat\epsilon_k\widehat\epsilon_k^\top/h$
on the same quadratic terms and then estimate
$C$ and $D$ from the regression coefficients. 
For TS-LS, we consider $m\in\{1,25,50,75,100\}$.
Using the true system parameters and the input distribution,
we approximate $\operatorname{tr}(V_m)$ in
Section~\ref{subsec:sampling_segment}.
The minimum occurs at $m=75$ for starts at a switch
and $m=50$ for random starts in both systems.
At these lengths, TS-LS has the lowest total MSE in all four
cases (Table~\ref{tab:bias_mse_comparison}).
The reduction ranges from $27\%$ to $41\%$ relative to the
better benchmark in each case.
Most of the gain comes from the lower MSE for $C$.
TS-LS also has lower bias than both benchmarks for $C$
in all four cases and for $D$ in three.

\begin{table}[!htbp]
\centering
\caption{Diffusion estimates and 95\% CIs for total MSE.
Bias is the Frobenius norm of the mean error.
Each TS-LS row uses one fixed $m$ across all runs.
An asterisk marks the length that minimizes the approximation
of $\operatorname{tr}(V_m)$.}
\label{tab:bias_mse_comparison}
\small
\renewcommand{\arraystretch}{0.98}
\setlength{\tabcolsep}{2pt}
\begin{tabular*}{\columnwidth}{@{\extracolsep{\fill}}lrrrrrc@{}}
\toprule
&\multicolumn{2}{c}{Bias ($\times10^{-3}$)}
&\multicolumn{4}{c}{MSE ($\times10^{-4}$)}\\
\cmidrule(lr){2-3}\cmidrule(lr){4-7}
Method & $C$ & $D$ & $C$ & $D$ & Total & 95\% CI for total\\
\midrule
\multicolumn{7}{@{}l}{\textit{Scalar system, start at a switch}}\\
KM regression & 8.03 & 3.08 & 3.76 & 0.70 & 4.46 & [4.14, 4.80]\\
Weighted GMM & 10.87 & 3.95 & 4.43 & 0.33 & 4.76 & [4.35, 5.21]\\
TS-LS ($m=1$) & 7.58 & 3.35 & 3.57 & 0.44 & 4.02 & [3.71, 4.34]\\
TS-LS ($m=25$) & \textbf{5.79} & \textbf{3.02} & 2.92 & 0.36 & 3.28 & [3.02, 3.55]\\
TS-LS ($m=50$) & 5.93 & 3.07 & 2.71 & \textbf{0.31} & 3.02 & [2.77, 3.27]\\
TS-LS ($m=75$)$^{*}$ & 5.94 & 3.03 & \textbf{2.32} & 0.32 & \textbf{2.64} & [2.42, 2.90]\\
TS-LS ($m=100$) & 6.76 & 3.58 & 4.04 & 0.89 & 4.94 & [3.72, 6.74]\\
\midrule
\multicolumn{7}{@{}l}{\textit{Scalar system, random start}}\\
KM regression & 7.57 & 3.15 & 3.19 & 0.75 & 3.95 & [3.68, 4.23]\\
Weighted GMM & 10.73 & 3.82 & 3.99 & \textbf{0.31} & 4.30 & [3.88, 4.83]\\
TS-LS ($m=1$) & 7.15 & 3.33 & 3.08 & 0.47 & 3.55 & [3.29, 3.83]\\
TS-LS ($m=25$) & \textbf{5.60} & 3.04 & 2.37 & 0.36 & 2.74 & [2.53, 2.96]\\
TS-LS ($m=50$)$^{*}$ & 5.64 & \textbf{3.00} & \textbf{2.34} & 0.32 & \textbf{2.67} & [2.45, 2.90]\\
TS-LS ($m=75$) & 6.07 & 3.33 & 3.54 & 0.63 & 4.17 & [3.30, 5.39]\\
TS-LS ($m=100$) & 6.17 & 3.62 & 3.67 & 0.87 & 4.55 & [3.74, 5.73]\\
\midrule
\multicolumn{7}{@{}l}{\textit{Motor, start at a switch}}\\
KM regression & 8.28 & \textbf{3.37} & 4.30 & 0.66 & 4.96 & [4.59, 5.31]\\
Weighted GMM & 13.66 & 4.86 & 4.25 & 0.38 & 4.63 & [4.30, 4.99]\\
TS-LS ($m=1$) & 7.83 & 3.62 & 3.78 & 0.45 & 4.22 & [3.89, 4.54]\\
TS-LS ($m=25$) & \textbf{6.40} & \textbf{3.37} & 3.19 & 0.38 & 3.57 & [3.30, 3.85]\\
TS-LS ($m=50$) & 6.57 & 3.39 & 3.02 & \textbf{0.33} & 3.36 & [3.08, 3.62]\\
TS-LS ($m=75$)$^{*}$ & 6.47 & 3.47 & \textbf{2.60} & 0.47 & \textbf{3.07} & [2.78, 3.39]\\
TS-LS ($m=100$) & 7.47 & 3.92 & 4.38 & 0.83 & 5.21 & [4.38, 6.38]\\
\midrule
\multicolumn{7}{@{}l}{\textit{Motor, random start}}\\
KM regression & 8.23 & 3.42 & 4.22 & 0.73 & 4.95 & [4.60, 5.31]\\
Weighted GMM & 13.82 & 4.81 & 4.36 & 0.37 & 4.74 & [4.38, 5.09]\\
TS-LS ($m=1$) & 7.81 & 3.60 & 3.82 & 0.48 & 4.30 & [3.99, 4.64]\\
TS-LS ($m=25$) & \textbf{5.97} & \textbf{3.19} & 3.20 & 0.38 & 3.58 & [3.32, 3.86]\\
TS-LS ($m=50$)$^{*}$ & 6.24 & 3.22 & \textbf{3.09} & \textbf{0.35} & \textbf{3.44} & [3.17, 3.72]\\
TS-LS ($m=75$) & 6.86 & 3.59 & 4.76 & 0.44 & 5.20 & [4.40, 6.25]\\
TS-LS ($m=100$) & 6.71 & 4.20 & 4.82 & 0.97 & 5.79 & [4.89, 6.90]\\
\bottomrule
\end{tabular*}
\end{table}

\subsection{Experiment 3: Optimal control of the motor}
\label{subsec:exp3}

We use the motor data from Experiment~2 to estimate the gain
$K$ that minimizes
\[
\mathbb E\int_0^\infty
(\|x(t)\|^2+u(t)^2)\,dt,\quad u(t)=-Kx(t).
\]
For TS-LS, we solve the stochastic Riccati equation using the motor estimates at the lengths marked in Table~\ref{tab:bias_mse_comparison}. Direct policy iteration (PI) uses the same data to estimate $K$ without estimating the system matrices. For Direct PI, we adapt Algorithm~1 of Pang and Jiang~\cite{Pang2023}. They assume independent noise sources and a positive definite additive noise covariance. The motor has no additive noise, and one Brownian motion drives both multiplicative terms. We fit the generator on quadratic state functions by least squares and solve the stationary policy evaluation equation at each iteration. At convergence, the value matrix must be positive definite.

We compare the estimates of the value matrix $P$ and gain $K$ with the solutions for the true motor model. For each method, we average the squared Frobenius errors over the runs in which it returns a solution. We use the same runs to compute its CIs. In Table~\ref{tab:motor_feedback}, Solved counts the runs that return a gain. Stable reports the percentage of all runs in which the gain stabilizes the true motor in mean square. Under both starting conditions, TS-LS has lower MSEs for $P$ and $K$ than Direct PI. Every gain that either method returns stabilizes the motor. The lower percentages for Direct PI reflect runs in which it returns no gain.

\begin{table}[H]
\centering
\caption{Motor control. MSEs and 95\% CIs use the runs with a solution.}
\label{tab:motor_feedback}
\small
\setlength{\tabcolsep}{3pt}
\begin{tabular*}{\columnwidth}{@{\extracolsep{\fill}}lrrcrcr@{}}
\toprule
& & \multicolumn{2}{c}{$P$ ($\times 10^{-2}$)} & \multicolumn{2}{c}{$K$ ($\times 10^{-2}$)} & \\
\cmidrule(lr){3-4}\cmidrule(lr){5-6}
Method & Solved & MSE & 95\% CI & MSE & 95\% CI & Stable\\
\midrule
\multicolumn{7}{@{}l}{\textit{Start at a switch}}\\
Direct PI & 832 & 144.82 & [117.86, 175.89] & 6.21 & [5.49, 6.98] & 83.2\%\\
TS-LS ($m=75$) & 1000 & \textbf{10.12} & [9.30, 10.99] & \textbf{0.33} & [0.30, 0.36] & \textbf{100\%}\\
\midrule
\multicolumn{7}{@{}l}{\textit{Random start}}\\
Direct PI & 825 & 124.65 & [94.54, 165.99] & 6.90 & [6.11, 7.77] & 82.5\%\\
TS-LS ($m=50$) & 1000 & \textbf{10.89} & [10.02, 11.78] & \textbf{0.35} & [0.32, 0.38] & \textbf{100\%}\\
\bottomrule
\end{tabular*}
\end{table}

\endgroup

\section{Conclusion}
This paper proposes a two-stage least-squares
method for identifying linear stochastic systems
with multiplicative noise from a single discretely
observed trajectory. We establish the consistency
and asymptotic normality of both estimators and
investigate the effects of the sampling interval
and segment length on estimation accuracy.
Future research may extend the proposed method
to systems with partial state observations or
measurement noise. Another interesting direction
is to develop recursive estimation algorithms
for online system identification and adaptive
control.


\begin{thebibliography}{99}

\bibitem{AitRami2000}
\textsc{M.~Ait Rami, X.~Y.~Zhou, and J.~B.~Moore},
\textit{Well-posedness and attainability of indefinite stochastic linear quadratic control in infinite time horizon},
Systems Control Lett., 41 (2000), pp.~123--133.

\bibitem{Boninsegna2018}
\textsc{L.~Boninsegna, F.~N{\"u}ske, and C.~Clementi},
\textit{Sparse learning of stochastic dynamical equations},
J. Chem. Phys., 148 (2018), art.~241723.

\bibitem{BrogatMotte2024}
\textsc{L.~Brogat-Motte, R.~Bonalli, and A.~Rudi},
\textit{Learning controlled stochastic differential equations},
preprint, arXiv:2411.01982, 2024.

\bibitem{Chiuso2012}
\textsc{A.~Chiuso and G.~Pillonetto},
\textit{System identification: A machine learning perspective},
Annu. Rev. Control Robot. Auton. Syst., 2 (2019), pp.~281--304.

\bibitem{Coppens2022}
\textsc{P.~Coppens and P.~Patrinos},
\textit{Provably stable learning control of linear dynamics with multiplicative noise},
IEEE Trans. Automat. Control, 69 (2024), pp.~5049--5064.

\bibitem{Di2021}
\textsc{B.~Di and A.~Lamperski},
\textit{Confidence bounds on identification of linear systems with multiplicative noise},
in Proceedings of the American Control Conference, 2021, pp.~2212--2217.

\bibitem{Hansen1982}
\textsc{L.~P.~Hansen},
\textit{Large sample properties of generalized method of moments estimators},
Econometrica, 50 (1982), pp.~1029--1054.

\bibitem{Hausler2024}
\textsc{E.~H{\"a}usler and H.~Luschgy},
\textit{On stable central limit theorems for multivariate discrete-time martingales},
preprint, arXiv:2407.18633, 2024.

\bibitem{HuangJiaZhou2025}
\textsc{Y.~Huang, Y.~Jia, and X.~Y.~Zhou},
\textit{Sublinear regret for a class of continuous-time linear-quadratic reinforcement learning problems},
SIAM J. Control Optim., 63 (2025), pp.~3452--3474.

\bibitem{ImkellerLederer1999}
\textsc{P.~Imkeller and C.~Lederer},
\textit{An explicit description of the Lyapunov exponents of the noisy damped harmonic oscillator},
Dynam. Stability Systems, 14 (1999), pp.~385--405.

\bibitem{Kessler1997}
\textsc{M.~Kessler},
\textit{Estimation of an ergodic diffusion from discrete observations},
Scand. J. Statist., 24 (1997), pp.~211--229.

\bibitem{Kessler1999}
\textsc{M.~Kessler and M.~S{\o}rensen},
\textit{Estimating equations based on eigenfunctions for a discretely observed diffusion process},
Bernoulli, 5 (1999), pp.~299--314.

\bibitem{Kristensen2004}
\textsc{N.~R.~Kristensen, H.~Madsen, and S.~B.~J{\o}rgensen},
\textit{Parameter estimation in stochastic grey-box models},
Automatica, 40 (2004), pp.~225--237.

\bibitem{LiSunYong2016}
\textsc{X.~Li, J.~Sun, and J.~Yong},
\textit{Mean-field stochastic linear quadratic optimal control problems: Closed-loop solvability},
Probab. Uncertain. Quant. Risk, 1 (2016), art.~2.

\bibitem{Ljung1978}
\textsc{L.~Ljung},
\textit{Convergence analysis of parametric identification methods},
IEEE Trans. Automat. Control, 23 (1978), pp.~770--783.

\bibitem{Ljung1999}
\textsc{L.~Ljung},
\textit{System Identification: Theory for the User},
Prentice Hall, 1999.

\bibitem{Nielsen2000}
\textsc{J.~N.~Nielsen, H.~Madsen, and H.~Melgaard},
\textit{Estimating parameters in discretely, partially observed stochastic differential equations},
Technical Report 07/2000, Department of Mathematical Modelling, Technical University of Denmark, Lyngby, Denmark, 2000.

\bibitem{Pang2023}
\textsc{B.~Pang and Z.-P.~Jiang},
\textit{Reinforcement learning for adaptive optimal stationary control of linear stochastic systems},
IEEE Trans. Automat. Control, 68 (2023), pp.~2383--2390.

\bibitem{Shoji1998}
\textsc{I.~Shoji and T.~Ozaki},
\textit{Estimation for nonlinear stochastic differential equations by a local linearization method},
Stoch. Anal. Appl., 16 (1998), pp.~733--752.

\bibitem{Simchowitz2018}
\textsc{M.~Simchowitz, H.~Mania, S.~Tu, M.~I.~Jordan, and B.~Recht},
\textit{Learning without mixing: Towards a sharp analysis of linear system identification},
in Proceedings of the 31st Conference on Learning Theory, Proc. Mach. Learn. Res., 75 (2018), pp.~439--473.

\bibitem{Singer2002}
\textsc{H.~Singer},
\textit{Parameter estimation of nonlinear stochastic differential equations: Simulated maximum likelihood versus extended Kalman filter and It{\^o}--Taylor expansion},
J. Comput. Graph. Statist., 11 (2002), pp.~972--995.

\bibitem{Soderstrom1989}
\textsc{T.~S{\"o}derstr{\"o}m and P.~Stoica},
\textit{System Identification},
Prentice Hall, 1989.

\bibitem{SunLiYong2016}
\textsc{J.~Sun, X.~Li, and J.~Yong},
\textit{Open-loop and closed-loop solvabilities for stochastic linear quadratic optimal control problems},
SIAM J. Control Optim., 54 (2016), pp.~2274--2308.

\bibitem{SunYong2018}
\textsc{J.~Sun and J.~Yong},
\textit{Stochastic linear quadratic optimal control problems in infinite horizon},
Appl. Math. Optim., 78 (2018), pp.~145--183.

\bibitem{UchidaYoshida2012}
\textsc{M.~Uchida and N.~Yoshida},
\textit{Adaptive estimation of an ergodic diffusion process based on sampled data},
Stochastic Process. Appl., 122 (2012), pp.~2885--2924.

\bibitem{VanOverschee1994}
\textsc{P.~Van Overschee and B.~De Moor},
\textit{N4SID: Subspace algorithms for the identification of combined deterministic-stochastic systems},
Automatica, 30 (1994), pp.~75--93.

\bibitem{WillemsBlankenship1971}
\textsc{J.~C.~Willems and G.~L.~Blankenship},
\textit{Frequency domain stability criteria for stochastic systems},
IEEE Trans. Automat. Control, 16 (1971), pp.~292--299.

\bibitem{Xing2020}
\textsc{Y.~Xing, B.~Gravell, X.~He, K.~H.~Johansson, and T.~Summers},
\textit{Linear system identification under multiplicative noise from multiple trajectory data},
in Proceedings of the American Control Conference, 2020, pp.~5157--5162.

\bibitem{Xing2022}
\textsc{Y.~Xing, B.~Gravell, X.~He, K.~H.~Johansson, and T.~Summers},
\textit{Identification of linear systems with multiplicative noise from multiple trajectory data},
Automatica, 144 (2022), art.~110486.

\bibitem{Young1970}
\textsc{P.~C.~Young},
\textit{An instrumental variable method for real-time identification of a noisy process},
Automatica, 6 (1970), pp.~271--287.

\bibitem{ZhouLi2000}
\textsc{X.~Y.~Zhou and D.~Li},
\textit{Continuous-time mean-variance portfolio selection: A stochastic LQ framework},
Appl. Math. Optim., 42 (2000), pp.~19--33.

\end{thebibliography}
\end{document}